\documentclass[11pt]{amsart}
\usepackage[T1]{fontenc}
\usepackage{lmodern}
\usepackage[margin=1in]{geometry}
\usepackage{amsmath,amssymb,amsthm}
\usepackage{booktabs}
\usepackage{array}
\newcolumntype{L}[1]{>{\raggedright\arraybackslash}p{#1}}
\usepackage[hidelinks]{hyperref}
\hypersetup{pdftitle={The generalized Fermat equation x\textasciicircum4 + y\textasciicircum5 = z\textasciicircum p},pdfauthor={Fumito Chiba}}
\newcommand{\thenamedthm}{}
\newtheorem*{namedthminner}{\thenamedthm}
\newenvironment{named}[1]{\renewcommand{\thenamedthm}{#1}\begin{namedthminner}}{\end{namedthminner}}
\theoremstyle{definition}
\newtheorem*{namedreminner}{\thenamedthm}
\newenvironment{namedrem}[1]{\renewcommand{\thenamedthm}{#1}\begin{namedreminner}}{\end{namedreminner}}
\theoremstyle{plain}

\title[The generalized Fermat equation $x^4+y^5=z^p$]{The generalized Fermat equation $x^4+y^5=z^p$}
\author{Fumito Chiba}
\address{Independent Researcher, Tokyo, Japan}
\email{f.chiba.0.0.2@gmail.com}
\urladdr{https://orcid.org/0009-0004-3363-0065}
\date{}

\begin{document}


\begin{abstract}

We prove that the equation $x^4+y^5=z^{11}$ has no solution in pairwise coprime nonzero integers. For every prime $p\ge 7$ we also prove that $x^4+y^5=z^p$ has no such solution with $3\nmid yz$ and $11\nmid x$, and, if $p\ne19$, none with $3\nmid z$ and $19\nmid xy$. No conjecture is assumed. Neither this equation nor the wider signature $(2,5,p)$ appears among the solved cases in two recent surveys on the generalized Fermat equation. The proof follows the modular method. To a solution we attach a Frey object: the rank-two hypergeometric motive $h(t)=H((\tfrac14,\tfrac34),(\tfrac15,\tfrac45)\mid t)$ over $\mathbb{Q}(\sqrt5)$ at $t=-y^5/x^4$, which is realised, up to a twist, by the Jacobian of a hyperelliptic curve. We prove that $h(t)$ is modular for every solution, determine its conductor at $2$ and at $\sqrt5$, and eliminate the Hilbert newforms of the $28$ resulting levels with two independent implementations. The divisibility conditions serve only to separate solutions from the trivial ones, those with $xyz=0$, whose newforms or reducible types survive every elimination; for $p=11$ they are not needed, because we determine the relevant points of certain modular curves by elliptic Chabauty. The construction of $h(t)$ and its congruence modulo $\sqrt5$ are taken from recent preprints, which we cite by version and theorem number. After this work was completed, OpenAI released a Lean proof of Beal's conjecture, which implies that $x^4+y^5=z^p$ has no such solution for any prime $p\ge3$; our proof is different and does not use it (Section 1.3).

\end{abstract}

\maketitle
\section{Introduction}

\subsection{The equation and the results}

Let $p$ be a prime. We call a solution of
\begin{equation*}
x^4+y^5=z^p,\qquad x,y,z\in\mathbb{Z},\qquad xyz\ne 0,\qquad \gcd(x,y,z)=1 \tag{1.1}
\end{equation*}
a \emph{primitive solution}. The integers $y$ and $z$ may be negative; a common prime factor of two of $x,y,z$ divides the third, so $x,y,z$ are pairwise coprime. Since $\tfrac14+\tfrac15+\tfrac1p<1$, the equation has only finitely many primitive solutions for each fixed $p$ \cite{DG}.

Our main result is that (1.1) has no primitive solution for $p=11$ (Theorem 2). For every prime $p\ge7$ we exclude the primitive solutions that satisfy explicit conditions on the divisibility of $x,y,z$ by small primes (Theorems 3, 4 and 5). Both results rest on the modularity of the Frey object attached to a solution (Theorem 1).

The equation is the case $a=x^2$ of the signature $(2,5,p)$. It is also the case $\{4,5,p\}$ of the Beal conjecture, which says that $A^x+B^y=C^z$, with positive integers $A,B,C$ and integer exponents greater than $2$, forces $A,B,C$ to have a common prime factor. Neither the equation nor the signature $(2,5,p)$ appears among the solved cases in \cite{RG} and \cite{CK25}; see Section 1.3. Computation is at the core of the proofs: the elimination runs over the Brandt modules of the icosian ring at the $28$ levels ($22$ of which carry cusp forms), with two independent implementations; the exponent $11$ is settled by elliptic Chabauty over number fields of degree $2$ and $4$; and finite certificates for several steps are checked in the kernel of Lean 4.

Our Frey object is the rank-two hypergeometric motive
\begin{equation*}
h(t)=H\big((\tfrac14,\tfrac34),(\tfrac15,\tfrac45)\mid t\big),\qquad t=-\frac{y^5}{x^4},\qquad 1-t=\frac{z^p}{x^4},
\end{equation*}
which is defined over $K=\mathbb{Q}(\sqrt5)$ with coefficients in $K$ \cite{GPV}. Up to a twist by a character of finite order it is realised by the Jacobian (Lemma 2.6) of the Frey hyperelliptic curve $Y^2=X^5+5yX^3+5y^2X+2x^2$ of the solution $(x^2,y,z)$ of $a^2+b^5=c^p$. Section 2 recalls the construction and fixes the normalisation $h_0(t)$ that we use.

\begin{named}{Theorem 1}[{Modularity}]
Let $p\ge 7$ be prime and let $(x,y,z)$ be a primitive solution of $x^4+y^5=z^p$. Then $h(-y^5/x^4)$ is modular: there is a cuspidal automorphic representation $\pi$ of $\mathrm{GL}_2(\mathbb{A}_K)$ of parallel weight $2$ whose $\lambda'$-adic Galois representations are those of $h_0(t)$, for every finite place $\lambda'$ of $K$.
\end{named}

\begin{named}{Theorem 2}[{The exponent $11$}]
The equation $x^4+y^5=z^{11}$ has no primitive solution.
\end{named}

\begin{named}{Theorem 3}
Let $p\ge 7$ be prime. Then $x^4+y^5=z^p$ has no primitive solution with $3\nmid yz$ and $11\nmid x$.
\end{named}

\begin{named}{Theorem 4}
Let $p\ge 7$ be prime. If $p\ne 19$, then $x^4+y^5=z^p$ has no primitive solution with $3\nmid z$ and $19\nmid xy$. If $p=19$, it has no primitive solution with $3\nmid z$ and $59\nmid xy$.
\end{named}

For $p=11$, Theorems 3 and 4 are contained in Theorem 2. One step of the proof of Theorem 2, the non-split Cartan case (Proposition 8.4), rests on a computation with a single implementation; for primitive solutions with $19\nmid xy$, or with $59\nmid xy$, the conclusion of Theorem 2 follows without it (Remark 8.6). For $p=7$, Theorems 3 and 4 are proved in Section 9 (Corollary 9.11).

\begin{named}{Theorem 5}[{The exponent $7$}]
The equation $x^4+y^5=z^7$ has no primitive solution with $3\nmid z$ and with either $3\nmid y$ and $11\nmid x$, or $19\nmid xy$. Moreover, for every prime $p\ge7$, the equation $x^4+y^5=z^p$ has no primitive solution with $5\mid z$ and $3\nmid z$.
\end{named}

A primitive solution with exponent $n$ gives one with exponent $p$ for every prime $p\mid n$, and the three arrangements of the Beal equation with exponents $4,5,p$ are all of the form (1.1) once $y$ and $z$ may be negative. Hence:

\begin{named}{Corollary 6}
Let $A,B,C$ be pairwise coprime positive integers and let $n$ be a positive integer.
\begin{enumerate}
\item If $11\mid n$, none of the equations $A^4+B^5=C^n$, $A^4+C^n=B^5$, $B^5+C^n=A^4$ holds.
\item If $n$ has a prime factor $p\ge 7$, none of these equations holds with $3\nmid BC$ and $11\nmid A$.
\end{enumerate}
\end{named}

\begin{proof}
The equations become (1.1) with $(x,y,z)$ equal to $(A,B,C^{n/p})$, $(A,-B,-C^{n/p})$ and $(A,-B,C^{n/p})$ respectively, where $p$ is a prime factor of $n$ as in the statement and we use that $p$ is odd. Apply Theorems 2 and 3.
\end{proof}

The trivial solutions $(\pm1,0,1)$, $(0,\pm1,\pm1)$ and $(\pm1,-1,0)$ of $x^4+y^5=z^p$ lie at $t=0$, $t=\infty$ and $t=1$. The first two have Frey motives with complex multiplication, by $\mathbb{Q}(\zeta_5)$ and by $K(i)$, and their Hilbert newforms survive every elimination test at every exponent; the third realises a reducible type. The side conditions of Theorems 3, 4 and 5 are exactly what is needed to separate a genuine solution from these points by local conditions: $3\nmid z$ excludes the reducible types (Proposition 5.3), and $3\nmid y$ with $11\nmid x$, or $19\nmid xy$, or $59\nmid xy$, excludes the CM newforms (Section 7). Each trivial solution violates them: $y=0$ is divisible by $3$ and by $19$, $x=0$ by $11$ and by $19$, and $z=0$ by $3$. At $p=11$ the separation is done globally instead, by determining rational points on modular curves (Section 8).

\subsection{Method}

We follow the modular method in the form of Darmon's program \cite{Dar00}, with the hypergeometric motives of Golfieri Madriaga, Pacetti and Rodriguez-Villegas \cite{GP24,GPV} as Frey objects. The steps are listed in Table 1, with the kind of each step: taken from the literature, a new argument given in this paper, or a computation. The computations are described in Appendix A, together with the independent implementations that confirm them; the use of generative AI is described under ``Acknowledgments and use of generative AI''.

\begin{table}[!htb]
\centering
\emph{Table 1. The steps of the proof.}\\*[3pt]
\small
\begin{tabular}{@{}L{0.06\textwidth}L{0.30\textwidth}L{0.24\textwidth}L{0.30\textwidth}@{}}
\toprule
step & statement & kind & where, and how it was checked \\
\midrule
1 & the congruence $h(t)\equiv E_t$ modulo $\sqrt5$ over $\mathbb{Q}(\zeta_{20})$ & literature \cite[Thm.~11.3]{GPV} (preprint); proof recalled & Lemma 2.1; 133 numerical checks \\
2 & descent of the congruence to $K$, for every $t$ & new argument & Proposition 2.4 \\
3 & modularity of $h(t)$ & new proof for $a=x^2$ in signature $(2,5,p)$; uses \cite{KT17}; see Section 1.3 & Theorem 1, Section 3; one computational lemma (Lemma 3.3), whose finite steps are kernel-checked in Lean (Appendix B) \\
4 & conductor at $2$ and at $\sqrt5$; the $28$ levels & new (Tate's algorithm by hand; Kummer theory) & Section 4; 2,432 and 1,295 computed confirmations \\
5 & irreducibility & proof plus computation & Section 5; three implementations; a sufficient finite check kernel-checked in Lean \\
6 & level lowering & literature & Section 6.1 \\
7 & elimination at the $28$ levels & computation & Section 6; two independent Brandt-module implementations \\
8 & the CM survivors & new argument plus exact check & Section 7; Lemma 7.2 and Table 4 also kernel-checked in Lean \\
9 & $p=11$: Borel and Cartan cases & computation (elliptic Chabauty) & Section 8; two (Borel), three ($\mathbb{Q}(\zeta_5)$) and one ($K(i)$) implementations; two sieves kernel-checked in Lean \\
10 & $p=7$ & local types at $2$ and at $\sqrt5$ plus computation & Section 9 \\
\bottomrule
\end{tabular}
\end{table}

No step uses the generalized Riemann hypothesis or any other conjecture. Every class group used in a step of a main theorem is either classical or certified by an unconditional computation, and ranks of Mordell--Weil groups are proved by descents with class groups certified unconditionally, never by a descent that assumes the generalized Riemann hypothesis; for two of them a theorem of Gross--Zagier type gives an independent proof (Appendix A.1).

\subsection{Previous work}

The equation $x^4+y^5=z^p$ does not appear among the solved cases in the survey of Ratcliffe and Grechuk \cite{RG}, nor does the signature $(2,5,p)$. The survey of Chen and Koutsianas \cite{CK25} of Darmon's program lists the Frey hyperelliptic curves of signature $(2,r,p)$ for $r=3,5,7,11$ but no Diophantine result for $(2,5,p)$.

The closest previous work is that of Cazorla Garc\'ia, Koutsianas and Villagra Torcomian \cite{CGKVT26}, who develop the modular method for $Ax^2+By^r=Cz^p$ with the same Frey hyperelliptic curve. They prove modularity for $r\ne 5$ and write that for $r=5$ they cannot prove a modularity result in general \cite[p.~10]{CGKVT26}. Theorem 1 proves modularity for $r=5$ in the case $a=x^2$; the proof uses two facts special to this case (Remark 3.5). Their Diophantine application, to $-5x^2+y^5=z^{2p}$ \cite[Thm.~1.3]{CGKVT26}, does not overlap with ours. The conductor of the $(2,r,p)$ Frey representation is studied by Chen and Villagra Torcomian at $2$ \cite{CVT25}, in the class that we call $Y_1$, and by Cazorla Garc\'ia and Villagra Torcomian at odd primes \cite{CGVT25}; Section 4 treats all $2$-adic classes and agrees with both where they overlap (Remark 4.6).

Three recent preprints overlap with parts of this paper. Jaswal \cite{Jas26} (October 2026) shows that $x^2+y^5=z^7$ has no solution in nonzero coprime integers, assuming a classification theorem from a thesis of Putz that has not appeared in a refereed journal. This would contain the case $p=7$ of (1.1); Theorem 5 does not use that assumption, but it needs side conditions. Mocanu, Pacetti and Villagra Torcomian \cite{MPV26} (11 December 2026) prove modularity for a wide class of rank-two hypergeometric motives over totally real fields. Their Theorem A applies to $h(t)$ when $1-t$ is not a square in $\mathbb{Q}(\zeta_{20})$; for a primitive solution this means that none of $\pm z$, $\pm5z$ is a square. Without this condition, their Theorem C uses for $r=5$ Serre's conjecture over $\mathbb{Q}(\sqrt5)$, which is known under the generalized Riemann hypothesis. Shmalo \cite{Shm26} (21 December 2026) proves, by a descent that uses theorems of Darmon--Merel and of Bennett--Skinner, that $\bar\rho_{E_t,5}$ is surjective for every primitive solution of (1.1) with $p\ge7$, where $E_t$ is the elliptic curve of Section 2.1 (the preprint states this for a curve that is $2$-isogenous to a quadratic twist of $E_t$), and deduces the modularity statement of Theorem 1; this also gives a proof of Lemma 3.3 without a computation. The same preprint proves that $\bar\rho_{h_0(t),\mathfrak{p}}$ is irreducible for every prime $p\ge7$ and every $\mathfrak{p}\mid p$ when $30\nmid z$; used in place of Proposition 5.3, this would weaken the condition $3\nmid z$ in Theorems 3 and 4 to $30\nmid z$. The proofs in this paper were found independently of these preprints and do not use them, and none of the three excludes solutions of (1.1) for an exponent other than $7$.

Golfieri Madriaga and Pacetti \cite{GP24} proposed hypergeometric motives as Frey objects, and Pacetti and Villagra Torcomian \cite{PVT} applied them to the signature $(5,p,3)$, assuming a conjecture on large images. Cazorla Garc\'ia, Pacetti and Villagra Torcomian \cite{CGPV} treat trivial solutions in general, under Darmon's large image conjecture, for signatures $(q,p,r)$ with $q>r>2$ primes; the exponent $4$ is not covered. The geometry of the family of abelian surfaces behind $h(t)$, with projective monodromy the Hecke triangle group $\Delta(2,5,\infty)$, is studied by Tiwari \cite{Tiw26a}. Zhou \cite{Zho25} derives explicit bounds for the generalized Fermat equation from inter-universal Teichm\"uller theory; the family $\{4,5,n\}$ is among the cases that remain open there.

Our results are explicit and use no conjecture; in exchange they need side conditions for $p\ne 11$. Local conditions of this kind also appear in Darmon's program elsewhere: Billerey, Chen, Dieulefait and Freitas solve $x^7+y^7=z^n$ for the solutions that satisfy certain $2$- or $7$-adic conditions \cite{BCDF25b}. An anonymous manuscript that has not been refereed \cite{Anon} claims that $x^4+y^5=z^p$ has no primitive solution for all sufficiently large primes $p$. We have not checked it. The computer-assisted proof of Chocian \cite{Cho26} for $x^3+y^5=z^7$ is close to ours in style: a proof map, and an account of which step rests on which computation.

In \cite{PB} the family $\{4,5,n\}$ appears as one of the families that bind explicit abc-type thresholds for the Beal conjecture, and \cite{PA} reports a search for solutions of the Beal equation with $C^z\le 2^{144}$. The present paper does not use either of them.

\emph{Note added on 23 December 2026.} On 15 December 2026, later on the day on which this work was completed, OpenAI released a Lean 4 proof of Beal's conjecture \cite{OAI26}: if $A^x+B^y=C^z$ with positive integers $A,B,C$ and integer exponents greater than $2$, then $A,B,C$ have a common prime factor. The formal proof was checked independently by Sutherland \cite{Sut26} and by the author \cite{Chi26}. After the changes of sign in the proof of Corollary 6, it implies that (1.1) has no primitive solution for any prime $p\ge 3$, so that the non-existence statements of this paper (Theorems 2 to 5 and Corollary 6) are special cases of it. The proof given here is different. It is the modular method with a hypergeometric Frey object, and it uses neither the abc conjecture nor the results of that release. We make the paper available for its method: the modularity of $h(t)$ at every primitive solution (Theorem 1), its conductor at $2$ and at $\sqrt5$, its local types at $\sqrt5$, and the elimination with the Brandt modules of the icosian ring.

\subsection{Dependence on preprints}

The construction of $h(t)$ over $K$ and the congruences that relate it to elliptic curves are taken from three preprints. In this sense every result of this paper is conditional on the statements listed in Table 2; nothing else that we use is unpublished, apart from our own computations and \cite{Fuj06}, one of the four sources quoted for level lowering in Theorem 6.1. We cite each preprint by its arXiv version, and give the theorem numbers of that version.

\begin{table}[!htb]
\centering
\emph{Table 2. The statements taken from preprints.}\\*[3pt]
\small
\begin{tabular}{@{}L{0.22\textwidth}L{0.46\textwidth}L{0.22\textwidth}@{}}
\toprule
source & statement used & where used \\
\midrule
\cite{GPV} (arXiv:2603.17978v1) & Def. 8.14 (the motive); Thm. 9.2 (defined over $K$, coefficients in $K$); Section 10.1 (Hodge--Tate weights); Thm. 1 = Thm. 8.15 (traces are finite hypergeometric sums); Thm. 3 = Thm. 11.3 (congruences); Prop. 7.28 ($t\mapsto 1/t$); App. A (local monodromy); Thm. 8.20, Prop. 3.12, Lemma 8.22 (monodromy of $h(t)$; Lemma 2.6) & Sections 2--5 \\
\cite{GP24} (arXiv:2412.08804v2) & Thm. 2.9 (reduction at primes not dividing $10$); Thm. 2.10 (congruence); Section 3.3 and Cor. A.5 (elliptic and hyperelliptic models) & Sections 2, 4, 5 \\
\cite{PVT} (arXiv:2512.17845v1) & Prop. 3.1 (the curve $C_5^+$); equations (23) and (29) & Section 4 (Lemma 4.3) \\
\bottomrule
\end{tabular}
\end{table}

We also use the elementary Clifford-theoretic Proposition 2.1 of Pacetti's preprint \cite{Pac25}, whose proof we repeat in the form we need (Proposition 2.4). In \cite{GPV}, Theorem 11.3 of version 1 is cited elsewhere as Theorem 10.3, the numbering of another version; we use the numbering of version 1 throughout.

\subsection{Notation}

Throughout, $K=\mathbb{Q}(\sqrt5)$, $\varphi=(1+\sqrt5)/2$, $\mathcal{O}_K=\mathbb{Z}[\varphi]$, and $\sigma$ is the non-trivial automorphism of $K$. The prime $2$ is inert in $K$; we write $\mathfrak{q}_2=(2)$, and $v$ or $\lambda=(\sqrt5)$ for the prime above $5$. A rational prime $\ell\ne 5$ splits in $K$ if $\ell\equiv\pm1\pmod 5$ and is inert otherwise. If $\ell$ splits we write $\ell\mathcal{O}_K=\mathfrak{q}\mathfrak{q}'$ with $\mathfrak{q}'=\sigma(\mathfrak{q})$. Let $F=\mathbb{Q}(\zeta_{20})$. Then $\mathrm{Gal}(F/K)\cong C_2\times C_2$, and its characters are $1$, $\chi_5$ (cutting out $\mathbb{Q}(\zeta_5)=K(\zeta_5)$), $\chi_{-1}$ (cutting out $K(i)$) and $\chi_5\chi_{-1}$. For $d\in K^\times$ we write $\chi_d$ for the character of $K(\sqrt d)/K$, so that $\chi_5=\chi_{-(5+\sqrt5)/2}$; we also write $\theta_2=\chi_2$. We always name a quadratic character by its field. For a prime $p$ we write $\chi_p$ for the mod-$p$ cyclotomic character when no confusion with $\chi_5$ is possible, and $\omega$ for its restriction to inertia. For a newform $f$ we write $a_\mathfrak{q}(f)$ for its Hecke eigenvalue at $\mathfrak{q}$; for a motive or an abelian variety $A$, $a_\mathfrak{q}(A)$ is the trace of Frobenius at $\mathfrak{q}$ on any $\lambda'$-adic realisation with $\lambda'\nmid\mathfrak{q}$.

\section{The Frey representation}

The material of Sections 2.1--2.3 is due to Golfieri Madriaga, Pacetti and Rodriguez-Villegas \cite{GP24,GPV}; we recall what we use. Proposition 2.4 is new.

\subsection{The auxiliary elliptic curve and the motive}

For $t\in\mathbb{P}^1\smallsetminus\{0,1,\infty\}$ let
\begin{equation*}
E_t:\ Y^2+XY=X^3+\tfrac{t}{64}X,\qquad \Delta(E_t)=\frac{t^2(1-t)}{2^{12}},\qquad j(E_t)=\frac{64(3t-4)^3}{(t-1)t^2}.
\end{equation*}

At $t=-y^5/x^4$ the substitution $X=X'/(16x^2)$, $Y=Y'/(64x^3)-X'/(32x^2)$ gives the model over $\mathbb{Q}$
\begin{equation*}
E_{x,y}:\ Y^2=X^3+4x^2X^2-4y^5X,\qquad \Delta=2^{12}y^{10}z^p, \tag{2.1}
\end{equation*}
with $c_4=2^6(4x^4+3y^5)$ and $c_6=-2^9x^2(8x^4+9y^5)$.

Let $h(t)=H((\tfrac14,\tfrac34),(\tfrac15,\tfrac45)\mid t)$ be the rank-two hypergeometric motive of \cite[Def.~8.14]{GPV}. By \cite[Thm.~9.2]{GPV} it is defined over $K$, as a family over $U_K$, $U=\mathbb{P}^1\smallsetminus\{0,1,\infty\}$, with coefficient field $K$. We normalise it by a Tate twist so that its Hodge--Tate weights are $\{0,1\}$ \cite[Section~10.1]{GPV}. For a finite place $\lambda'$ of $K$ we write $\rho_{h(t),\lambda'}:G_K\to\mathrm{GL}_2(K_{\lambda'})$ for its $\lambda'$-adic realisation and $\mathcal{H}_{\lambda'}$ for the corresponding lisse sheaf on $U_K$. By \cite[Thm.~1~=~Thm.~8.15]{GPV} the trace of $\rho_{h(t),\lambda'}$ at a prime $\mathfrak{q}\nmid 10\lambda'$ at which $t$ is a unit with $t\not\equiv1$ is the finite hypergeometric sum $H_\mathfrak{q}((\tfrac14,\tfrac34),(\tfrac15,\tfrac45)\mid t)$.

Up to a twist by a character of finite order, $h(t)$ is realised by an abelian surface over $K$ with real multiplication by $\mathcal{O}_K$ (Lemma 2.6). An explicit model is the Jacobian $J_{x,y}$ of
\begin{equation*}
C_{x,y}:\ Y^2=X^5+5yX^3+5y^2X+2x^2, \tag{2.2}
\end{equation*}
the Frey hyperelliptic curve of signature $(2,5,p)$ \cite[Table~5]{CK25}, \cite[Section~6.3]{CGVT25}, \cite[Section~3]{CGKVT26} at the solution $(x^2,y,z)$; equivalently, $J_{x,y}$ is isomorphic over $\mathbb{Q}$ to the Jacobian of $C_t: Y^2=X^5-5tX^3+5t^2X+2t^2$. The real multiplication is that of the family of Tautz, Top and Verberkmoes \cite{TTV91} and is defined over $K$. The conductor of $\rho_{h(t),\lambda'}$ at a prime $\mathfrak{q}$ of $K$ does not depend on $\lambda'\nmid\mathfrak{q}$ \cite[IX]{SGA7}.

\subsection{The congruence over \texorpdfstring{$F$}{F}}

\begin{named}{Lemma 2.1}[{\cite[Thm.~3~and~Thm.~11.3]{GPV}; see also \cite[Thm.~2.10]{GP24}}]
Let $\mathfrak{Q}$ be a prime of $F=\mathbb{Q}(\zeta_{20})$ with $\mathfrak{Q}\nmid 10$, and let $t_0\in\mathcal{O}_F$ with $t_0\not\equiv0,1\pmod{\mathfrak{Q}}$. Then
\end{named}

\begin{equation*}
\mathrm{Tr}\,\rho_{h(t_0),\lambda}(\mathrm{Frob}_\mathfrak{Q})\equiv a_\mathfrak{Q}(E_{t_0})\pmod{\lambda}.
\end{equation*}

Consequently $\bar\rho_{h(t_0),\lambda}|_{G_F}^{\mathrm{ss}}\cong\bar\rho_{E_{t_0},5}|_{G_F}^{\mathrm{ss}}$ for every $t_0\in F\smallsetminus\{0,1\}$.

\begin{proof}
This is the case $\ell=5$, $(a,b)=(\tfrac14,\tfrac34)$, $(c,d)=(\tfrac15,\tfrac45)$, $(c',d')=(1,1)$ of \cite[Thm.~11.3]{GPV}; note that $\tfrac15$ and $\tfrac45$ are congruent to $1$ in the sense of \cite{GPV} for the prime $5$. The proof is elementary. By \cite[Thm.~1]{GPV} the trace is the finite hypergeometric sum $H_\mathfrak{Q}((\tfrac14,\tfrac34),(\tfrac15,\tfrac45)\mid t_0)$, a sum of products and quotients of Gauss sums for the residue field of $\mathfrak{Q}$. Replacing the parameters $\tfrac15,\tfrac45$ by $1$ multiplies the underlying multiplicative characters by a character of order $5$, whose values are congruent to $1$ modulo every prime above $5$, and Gauss sums are units at the primes above $5$; so the two sums are congruent \cite[p.~46]{GPV}. The second sum is $H_\mathfrak{Q}((\tfrac14,\tfrac34),(1,1)\mid t_0)=a_\mathfrak{Q}(E_{t_0})$ \cite{BCM15}, \cite[Section~3.3]{GP24}, \cite[(29)]{PVT}. A Tate twist changes traces by a power of $N\mathfrak{Q}$, which is harmless modulo $\lambda$ because $N\mathfrak{Q}\equiv1\pmod{20}$. The last assertion follows from the Chebotarev density theorem and the Brauer--Nesbitt theorem.
\end{proof}

\begin{namedrem}{Remark 2.2}
We checked Lemma 2.1 numerically with an independent implementation of the Gauss-sum formula: for $7$ values of $t_0$ and all primes $\ell\equiv1\pmod{20}$ with $\ell<1000$, all $133$ congruences hold.
\end{namedrem}

\subsection{Descent to \texorpdfstring{$K$}{K} for every parameter}

The congruence of Lemma 2.1 holds over $F$, and $\mathrm{Gal}(F/K)\cong C_2\times C_2$ is not cyclic. In \cite[Section~5]{GP24} the passage from $F$ to $K$ uses that $F/K$ is cyclic, which fails here; passing to $K$ point by point would need $\bar\rho_{E_{t_0},5}|_{G_F}$ to be absolutely irreducible at the given $t_0$. We avoid both problems by working with the whole family, following the mechanism of \cite[Cor.~2.2]{Pac25} (used in \cite[Rem.~3.3]{PVT}).

\begin{named}{Lemma 2.3}[{Monodromy}]
The image of the geometric fundamental group $\pi_1(U_{\bar{\mathbb{Q}}})$ acting on $E_t[5]$ is $\mathrm{SL}_2(\mathbb{F}_5)$. In particular $E_t[5]$ is absolutely irreducible as a representation of $\pi_1(U_L)$ for every number field $L$.
\end{named}

\begin{proof}
Let $G$ be the image. The Weil pairing gives $G\subset\mathrm{SL}_2(\mathbb{F}_5)$. At $t=1$ the curve $E_t$ has multiplicative reduction with $\mathrm{ord}_{t-1}\Delta=1$ and $c_4(1)\ne0$, so a generator of tame inertia at $t=1$ acts on $E_t[5]$ as a transvection. If $G$ were reducible, $E_t$ would have a cyclic $5$-isogeny over $\bar{\mathbb{Q}}(t)$, so $j:U_{\bar{\mathbb{Q}}}\to\mathbb{A}^1$ would factor through the forgetful map $X_0(5)\to X(1)$, of degree $6$; but $j(E_t)$ has degree $3$ as a rational function of $t$. Hence $G$ is irreducible and contains an element of order $5$, so $G=\mathrm{SL}_2(\mathbb{F}_5)$ \cite[Prop.~15]{Ser72}.
\end{proof}

\begin{named}{Proposition 2.4}[{Descent}]
There is a unique character $\chi_0:\mathrm{Gal}(F/K)\to\{\pm1\}$ such that for every $t_0\in K\smallsetminus\{0,1\}$
\end{named}

\begin{equation*}
\bar\rho_{h(t_0),\lambda}^{\mathrm{ss}}\cong\big(\bar\rho_{E_{t_0},5}|_{G_K}\otimes\chi_0\big)^{\mathrm{ss}},
\end{equation*}
and $\bar\rho_{h(t_0),\lambda}\cong\bar\rho_{E_{t_0},5}|_{G_K}\otimes\chi_0$ for every choice of lattice when $\bar\rho_{E_{t_0},5}|_{G_K}$ is irreducible. No condition on $t_0$ is needed.

\begin{proof}
Let $\bar{\mathcal H}$ be the reduction modulo $\lambda$ of a $\pi_1(U_K)$-stable lattice in $\mathcal{H}_\lambda$, and $\bar{\mathcal E}=E_t[5]$. Both are lisse sheaves of $\mathbb{F}_5$-vector spaces of rank $2$ on $U_K$.

\begin{enumerate}
\item \emph{Spreading out.} Choose a finite set $S$ of rational primes containing $2$ and $5$ such that $\bar{\mathcal H}|_{U_F}$ and $\bar{\mathcal E}|_{U_F}$ extend to lisse sheaves on $\mathcal{U}=\mathbb{P}^1_{\mathcal{O}_F[1/S]}\smallsetminus\{0,1,\infty\}$. The map $\pi_1(U_F)\to\pi_1(\mathcal{U})$ is surjective.
\item \emph{Frobenius traces.} Let $u$ be a closed point of $\mathcal{U}$ whose residue field is a prime field $\mathbb{F}_\ell$; it lies over a prime $\mathfrak{Q}$ of $F$ of degree one and a point $\bar t_0\in\mathbb{F}_\ell\smallsetminus\{0,1\}$. Lifting $\bar t_0$ to $t_0\in\mathcal{O}_F$ and applying Lemma 2.1 gives $\mathrm{Tr}(\mathrm{Frob}_u\mid\bar{\mathcal H})=\mathrm{Tr}(\mathrm{Frob}_u\mid\bar{\mathcal E})$. These closed points have Dirichlet density one, so their Frobenius elements are dense in $\pi_1(\mathcal{U})$ by the Chebotarev density theorem for schemes of finite type over $\mathbb{Z}$ \cite[Thm.~7]{Ser65}. Hence the traces of $\bar{\mathcal H}$ and $\bar{\mathcal E}$ agree on $\pi_1(U_F)$. As $2$ is invertible in $\mathbb{F}_5$, traces of $2$-dimensional representations determine determinants, so $\bar{\mathcal H}^{\mathrm{ss}}\cong\bar{\mathcal E}$ on $\pi_1(U_F)$ by Brauer--Nesbitt; since $\bar{\mathcal E}|_{\pi_1(U_F)}$ is irreducible (Lemma 2.3), $\bar{\mathcal H}\cong\bar{\mathcal E}$ on $\pi_1(U_F)$.
\item \emph{Clifford theory.} The subgroup $\pi_1(U_F)\subset\pi_1(U_K)$ is normal with quotient $\mathrm{Gal}(F/K)$. By Lemma 2.3 and Schur's lemma, $\mathrm{Hom}_{\pi_1(U_F)}(\bar{\mathcal E},\bar{\mathcal H})$ is a line over $\mathbb{F}_5$, on which $\pi_1(U_K)$ acts through a character $\chi_0$ of $\mathrm{Gal}(F/K)$; then $\bar{\mathcal H}\cong\bar{\mathcal E}\otimes\chi_0$ as representations of $\pi_1(U_K)$ \cite[Prop.~2.1]{Pac25}. Since $\mathrm{Gal}(F/K)$ has exponent $2$, $\chi_0$ is quadratic. It is unique because $\bar{\mathcal E}\not\cong\bar{\mathcal E}\otimes\chi$ for $\chi\ne1$: compare traces at a Frobenius element $\mathrm{Frob}_u$ with $\chi(\mathrm{Frob}_u)=-1$ and nonzero trace.
\item \emph{Specialisation.} A point $t_0\in U(K)$ gives a section $s_{t_0}:G_K\to\pi_1(U_K)$, and $\bar{\mathcal H}\circ s_{t_0}$ is the reduction of a lattice in $\rho_{h(t_0),\lambda}$. Pulling back the isomorphism of step 3 gives the claim; for other lattices the semisimplifications agree, and they are all isomorphic when $\bar\rho_{E_{t_0},5}|_{G_K}$ is irreducible. \qedhere
\end{enumerate}
\end{proof}

\begin{namedrem}{Definition 2.5}
Put $h_0(t)=h(t)\otimes\chi_0$. Then $\bar\rho_{h_0(t),\lambda}^{\mathrm{ss}}\cong\bar\rho_{E_t,5}|_{G_K}^{\mathrm{ss}}$ for every $t\in K\smallsetminus\{0,1\}$, and $h_0(t)$ is modular if and only if $h(t)$ is.
\end{namedrem}

For $t\in K\smallsetminus\{0,1\}$ let $C_t:Y^2=f_t(X)=X^5-5tX^3+5t^2X+2t^2$, so that $C_{x,y}\cong C_t$ over $\mathbb{Q}$ for $t=-y^5/x^4$; let $J_t$ be its Jacobian, and let $E'_t:T^2=S^3+2t^2S^2+t^5S$, the quadratic twist of $E_t$ by $\mathbb{Q}(\sqrt2)$, so that $\rho_{E'_t}\cong\rho_{E_t}\otimes\theta_2$ on $G_K$.

\begin{named}{Lemma 2.6}
For every $t\in K\smallsetminus\{0,1\}$ and every finite place $\lambda'$ of $K$,
\begin{equation*}
\rho_{h_0(t),\lambda'}\cong\rho_{J_t,\lambda'}\otimes\chi_5\theta_2,
\end{equation*}
where the real multiplication of $J_t$ is normalised so that the local monodromy of the family at $t=0$ has trace $\zeta_5+\zeta_5^{-1}$ on $\rho_{J_t,\lambda'}$ (the other normalisation replaces $\rho_{J_t,\lambda'}$ by its Galois conjugate).
\end{named}

\begin{proof}
Write $X(t)=J_t\otimes\chi_5\theta_2$.

\emph{Step 1 (a dihedral cover).} Let $D_t:W^2=u(u^{10}+2t^2u^5+t^5)$. Since $X^5-5tX^3+5t^2X=u^5+t^5u^{-5}$ for $X=u+t/u$, the maps $(u,W)\mapsto(u+t/u,\,W/u^3)$ and $(u,W)\mapsto(u^5,\,Wu^2)$ are morphisms $D_t\to C_t$ and $D_t\to E'_t$. Over $K(\zeta_5)$ the automorphisms $\sigma(u,W)=(\zeta_5u,\zeta_5^3W)$ and $\iota(u,W)=(t/u,\,t^3W/u^6)$ generate a dihedral group $G$ of order $10$, with $C_t=D_t/\langle\iota\rangle$, $E'_t=D_t/\langle\sigma\rangle$, and $D_t/G$ of genus $0$. Hence, as a representation of $G\times G_{K(\zeta_5)}$,
\begin{equation*}
H^1(D_t)\cong\big(\mathrm{sgn}\otimes H^1(E'_t)\big)\oplus(\rho_1\otimes M_1)\oplus(\rho_2\otimes M_2),\qquad H^1(C_t)=H^1(D_t)^{\iota}=M_1\oplus M_2,
\end{equation*}
where $\rho_1,\rho_2$ are the two-dimensional irreducible representations of $G$; the real multiplication of $J_t$ is induced by $\sigma+\sigma^{-1}$, and $M_1$, $M_2$ are its two eigenspaces. Let $\ell\equiv1\pmod5$ be a prime and $\bar t\in\mathbb{F}_\ell\smallsetminus\{0,1\}$. Over $\mathbb{F}_\ell$ the group $G$ is defined and commutes with Frobenius, so $a(D_{\bar t})=a(E'_{\bar t})+2a(C_{\bar t})$, where $a(\cdot)=\ell+1-\#(\cdot)(\mathbb{F}_\ell)$. As $\sigma$ acts freely on $D_{\bar t}(\mathbb{F}_\ell)$ outside the two points with $u=0$ and $u=\infty$, $\#D_{\bar t}(\mathbb{F}_\ell)\equiv2$ and $a(D_{\bar t})\equiv0\pmod5$; hence $a(C_{\bar t})\equiv2a(E'_{\bar t})\pmod5$. By Lemma 2.8, $a(C_{\bar t})=\alpha+\sigma(\alpha) \equiv2\alpha\pmod{\sqrt5}$, where $\alpha$ is the trace of Frobenius on $\rho_{J_{\bar t},\sqrt5}$; so $\alpha\equiv\theta_2(\ell)\,a(E_{\bar t})\pmod{\sqrt5}$. These points have density one among the closed points of $\mathbb{P}^1_{\mathcal{O}_{K(\zeta_5)}[1/10]}\smallsetminus\{0,1,\infty\}$. As in the proof of Proposition 2.4 (Chebotarev, Brauer--Nesbitt and Lemma 2.3), $J_t[\sqrt5]\otimes\theta_2\cong E_t[5]$ as representations of $\pi_1(U_{K(\zeta_5)})$. Since $K(\zeta_5)/K$ is cyclic, Clifford theory gives a unique $\chi\in\{1,\chi_5\}$ with $J_t[\sqrt5]\otimes\theta_2\cong E_t[5]\otimes\chi$ as representations of $\pi_1(U_K)$.

\emph{Step 2 (one point).} At the primes above $19$ one has $\chi_5=\theta_2=-1$, and for $t=2$, $a(E_2)=-2$ and $a(C_2)=-4$ over $\mathbb{F}_{19}$. If $\chi=1$, Step 1 would give $a(C_2)\equiv2\theta_2a(E_2)=4\pmod5$; but $a(C_2)\equiv1\pmod 5$. Hence $\chi=\chi_5$: for every $t$, $\bar\rho_{X(t),\sqrt5}^{\mathrm{ss}}\cong\bar\rho_{E_t,5}|_{G_K}^{\mathrm{ss}}$.

\emph{Step 3 (rigidity).} The local monodromy of the family $J_t$ has order $5$ at $t=0$ (the curve $C_{x,y}$ is smooth at $y=0$ and $t=-y^5/x^4$), with eigenvalues $\zeta_5^{\pm1}$ on one real-multiplication piece and $\zeta_5^{\pm2}$ on the other; order $4$ at $t=\infty$ (smooth at $x=0$), with eigenvalues $\pm i$, its square being the hyperelliptic involution; and it is a non-trivial unipotent element at $t=1$, where $C_t$ acquires two nodes (proof of Lemma 5.1) and each piece has toric rank one. By \cite[Thm.~8.20~and~Prop.~3.12]{GPV}, the geometric monodromy of $h(t)$ is the hypergeometric monodromy with eigenvalues $\pm i$ at $\infty$, $\zeta_5^{\pm1}$ at $0$, and a pseudo-reflection at $1$. Both monodromy groups are irreducible \cite[Prop.~3.3]{BH89}, so they are conjugate by Levelt's theorem \cite[Thm.~3.5]{BH89}, and $\rho_{h(t),\lambda'}\cong\rho_{J_t,\lambda'}\otimes\psi$ for a character $\psi$ of $G_K$ independent of $t$ \cite[Lemma~8.22]{GPV}. At a closed point $u$ of $\mathbb{P}^1_{\mathcal{O}_K[1/10]}\smallsetminus\{0,1,\infty\}$ where the trace of Frobenius on $J_t$ is nonzero, $\psi(\mathrm{Frob}_u)$ is the quotient of the two traces, an element of $K$, and it has absolute value $1$ at both real places, because the Frobenius eigenvalues on both sides have absolute value $N(u)^{1/2}$; so $\psi(\mathrm{Frob}_u)=\pm1$. The geometric monodromy of $J_t$ is Zariski dense in $\mathrm{SL}_2$ (it is irreducible and contains a non-trivial unipotent element), so in every coset of the geometric fundamental group the elements with nonzero trace form a non-empty open subset, which contains Frobenius elements by Chebotarev. As $\psi$ is continuous and constant on these cosets, $\psi=\pm1$ on all of $G_K$, i.e. $\psi^2=1$.

\emph{Step 4 (the twist).} Then $h_0(t)=h(t)\otimes\chi_0\cong X(t)\otimes\nu$ with $\nu=\psi\chi_0\chi_5\theta_2$ quadratic. By Proposition 2.4 and Step 2, the reductions modulo $\sqrt5$ of $h_0(t)$ and of $X(t)$ are both isomorphic to $E_t[5]$, up to semisimplification, for every $t$; so $E_t[5]\otimes\bar\nu\cong E_t[5]$ on $\pi_1(U_K)$, which forces $\bar\nu=1$ (step 3 of the proof of Proposition 2.4). A quadratic character with trivial reduction modulo $\sqrt5$ is trivial, so $\nu=1$.
\end{proof}

The proof uses one computation, Step 2. As a check, for $14$ values of $t$ and every prime $\ell<700$ that splits in $K$ (all four classes of $\ell$ modulo $20$), the characteristic polynomial of Frobenius on $J_{x,y}$ is congruent modulo $5$ to $(T^2-\varepsilon_\ell a_\ell(E_t)T+\ell)^2$ with $\varepsilon_\ell=\chi_5(\ell)\theta_2(\ell)$, and the identity and the congruence of Steps 1 and 2 hold on all fibres at many primes (Appendix A.9). The trace tables of Sections 6--9 are those of $h_0(t)$; they were computed in four independent ways (finite hypergeometric sums, the rigid local system, and two point counts on $C_t$), with complete agreement on all $t$ modulo every prime of norm at most $400$ (Appendix A.2). Since $\chi_5\theta_2$ is invariant under $\mathrm{Gal}(K/\mathbb{Q})$, Lemma 2.8(3) below holds for $h_0$ as well as for $J_{x,y}$.

\subsection{Reduction away from \texorpdfstring{$2$}{2} and \texorpdfstring{$5$}{5}}

\begin{named}{Lemma 2.7}[{Reduction at $\ell\nmid10$; \cite[Thm.~2.9]{GP24}}]
Let $(x,y,z)$ be a primitive solution with $p\ge7$, and let $\mathfrak{l}$ be a prime of $K$ above a rational prime $\ell\nmid10p$. At most one of $x,y,z$ is divisible by $\ell$, and:
\begin{enumerate}
\item if $\ell\nmid xyz$, then $J_{x,y}$ has good reduction at $\mathfrak{l}$, with special fibre the reduction of $C_t$ at $\bar t=t\bmod\ell\in\mathbb{F}_\ell\smallsetminus\{0,1\}$;
\item if $\ell\mid y$, then $J_{x,y}$ has good reduction at $\mathfrak{l}$ (the local monodromy at $t=0$ has order $5$ and $5\mid v_\ell(t)$), with special fibre $Y^2=X^5+2c^2$, $c\equiv x$; it has complex multiplication by $\mathbb{Q}(\zeta_5)$;
\item if $\ell\mid x$, then $J_{x,y}$ has good reduction at $\mathfrak{l}$ (the local monodromy at $t=\infty$ has order $4$ and $4\mid v_\ell(t)$), with special fibre $Y^2=X^5+5bX^3+5b^2X$, $b\equiv y$; it has complex multiplication by $K(i)$;
\item if $\ell\mid z$, then $J_{x,y}$ has multiplicative reduction at $\mathfrak{l}$; as $p\mid v_\ell(1-t)$, the representation $\bar\rho_{h_0(t),\mathfrak{p}}$ is unramified at $\mathfrak{l}$ for every $\mathfrak{p}\mid p$, and $\bar\rho_{h_0(t),\mathfrak{p}}(\mathrm{Frob}_\mathfrak{l})$ has eigenvalues $\{\epsilon,\epsilon N\mathfrak{l}\}$ with $\epsilon=\pm1$.
\end{enumerate}
\end{named}

\begin{named}{Lemma 2.8}[{Traces}]
Let $\ell\nmid10$ be a prime and $\mathfrak{l}\mid\ell$ a prime of $K$ at which $J_{x,y}$ has good reduction.
\begin{enumerate}
\item If $\ell$ splits, the characteristic polynomial of $\mathrm{Frob}_\ell$ on the special fibre is $(T^2-\alpha T+\ell)(T^2-\sigma(\alpha)T+\ell)$ with $\alpha\in\mathcal{O}_K$, and the traces at $\mathfrak{l}$ and $\sigma(\mathfrak{l})$ are $\alpha$ and $\sigma(\alpha)$ in some order. We write $s=\alpha+\sigma(\alpha)$, $n=\alpha\sigma(\alpha)$, and $s^2-4n=5v^2$ with $v\in\mathbb{Z}$, so that $\alpha=(s\pm v\sqrt5)/2$.
\item If $\ell$ is inert, the characteristic polynomial is $T^4+s_2T^2+\ell^2$, and the trace of $\mathrm{Frob}_\mathfrak{l}$ ($N\mathfrak{l}=\ell^2$) is $a_\mathfrak{l}=-s_2\in\mathbb{Z}$.
\item If $\ell$ splits, $a_{\sigma(\mathfrak{l})}=\sigma(a_\mathfrak{l})$.
\end{enumerate}
\end{named}

\begin{proof}
The real multiplication is defined over $K$, so $G_K$ acts $\mathcal{O}_K$-linearly on the Tate modules. For $\tau\in G_\mathbb{Q}\smallsetminus G_K$ one has $\tau[r]\tau^{-1}=[\sigma(r)]$, and conjugation by $\tau$ maps $\mathrm{Frob}_\mathfrak{l}$ to $\mathrm{Frob}_{\sigma(\mathfrak{l})}$ and is $\sigma$-semilinear; this gives (1) and (3), as the traces lie in $K$ and do not depend on $\lambda'$. For inert $\ell$, $F=\mathrm{Frob}_\ell$ anticommutes with $[\sqrt5]$, so its eigenvalues are $\pm\alpha_0,\pm\beta_0$, and $F^2=\mathrm{Frob}_\mathfrak{l}$ has trace $\alpha_0^2+\beta_0^2=-s_2$ on each $\lambda'$-adic piece.
\end{proof}

Lemma 2.8(3) was also checked on the trace tables: on all $6{,}062$ generic and all degenerate pairs of primes above the split primes $\ell\le400$ the values at $\mathfrak{q}$ and $\mathfrak{q}'$ of the point-count table (iv) of Appendix A.2, labelled separately at each of the two primes, satisfy it.

\section{Modularity}

\begin{named}{Lemma 3.1}
Let $(x,y,z)$ be a primitive solution. Then $E_t$ has good or multiplicative reduction at $5$: good if $5\nmid xyz$; multiplicative of type $I_{10k}$ if $5^k\parallel y$; multiplicative of type $I_{pk}$ if $5^k\parallel z$; good ordinary if $5\mid x$.
\end{named}

\begin{proof}
If $5\nmid xyz$ then $t$ and $1-t$ are $5$-adic units and $\Delta(E_t)$ is a unit. If $5^k\parallel y$ then $v_5(t)=5k$, $c_4\equiv1$ and $v_5(\Delta)=10k$. If $5^k\parallel z$ then $v_5(1-t)=pk$ and $c_4\equiv\tfrac14$. If $5^k\parallel x$ then $v_5(t)=-4k$; the change of variables $X=u^2X'$, $Y=u^3Y'$ with $u=5^{-k}$ gives $Y'^2+5^kX'Y'=X'^3+a_4'X'$ with $a_4'=5^{4k}t/64$ a unit and $v_5(\Delta')=0$; the reduction $Y^2=X^3+\bar a_4'X$ has $j=1728$ and is ordinary because $5\equiv1\pmod4$.
\end{proof}

\begin{named}{Lemma 3.2}
Let $E/\mathbb{Q}$ have good or multiplicative reduction at $5$, with $\bar\rho_{E,5}$ irreducible. Then $\bar\rho_{E,5}|_{G_{\mathbb{Q}(\zeta_5)}}$ is absolutely irreducible.
\end{named}

\begin{proof}
The representation $\bar\rho=\bar\rho_{E,5}$ is odd, hence absolutely irreducible. If $\bar\rho|_{G_{\mathbb{Q}(\zeta_5)}}$ were absolutely reducible, Clifford theory for the cyclic extension $\mathbb{Q}(\zeta_5)/\mathbb{Q}$ would give $\bar\rho\cong\mathrm{Ind}_{\mathbb{Q}(\sqrt5)}^{\mathbb{Q}}\psi$, so the projective image would be dihedral of order dividing $8$ or $12$, with no element of order $5$, and the projective image of the inertia group $I_5$ would contain a reflection, as $5$ ramifies in $\mathbb{Q}(\sqrt5)$. If the image of $I_5$ is tame it is cyclic, with an element of projective order $4$ (ordinary or multiplicative reduction) or $6$ (supersingular reduction); but a cyclic subgroup of a dihedral group that contains a reflection has order at most $2$. Otherwise the image of $I_5$ contains an element of order $5$. Both are impossible.
\end{proof}

\begin{named}{Lemma 3.3}[{computed}]
For every primitive solution with $p\ge7$, the curve $E_t$ has no $\mathbb{Q}$-rational $5$-isogeny.
\end{named}

\begin{proof}
The curve $E_t$ has the rational $2$-torsion point $(0,0)$, so a rational $5$-isogeny gives a non-cuspidal rational point of $X_0(10)$, which has genus $0$. Writing $t$ through the parametrisation of $X_0(10)$ and imposing $t=-y^5/x^4$ and $1-t=z^p/x^4$, with factorisations in $\mathbb{Z}[i]$ and $\mathcal{O}_K$, reduces the condition to rational points of a fixed shape on $140$ explicit twists of curves of genus $3$; the list of twists is complete by an elementary analysis of the $2$-adic valuations of coprime solutions (for a primitive solution exactly one of $x,y$ can be even, so $v_2(t)=5v_2(y)-4v_2(x)$ lies in $5\mathbb{Z}_{\ge0}\cup4\mathbb{Z}_{\le0}$).

\begin{enumerate}
\item For $131$ of the $140$ twists there is no point of the required shape over $\mathbb{Z}_2$ or $\mathbb{Z}_5$. This is certified by finite covers of the relevant residue discs. The certificates were produced by two independent programs. A Lean 4 proof checks them in the kernel together with a soundness theorem, and it excludes one more twist by the same argument at $2$ (Appendix B).
\item The $9$ twists not excluded by the two programs are isomorphic over $\mathbb{Q}$ to one of two curves $X_1$, $X_2$, by explicit changes of variables. Each of $X_1(\mathbb{Q})$ and $X_2(\mathbb{Q})$ consists of $8$ points. Over $K$ each $X_i$ maps to a curve $D$ of genus one whose Jacobian has $j$-invariant $1728$ and Mordell--Weil rank $1$ over $K$, and the points of $X_i$ come from the points of $D$ with rational $x$-coordinate, which are determined by elliptic Chabauty over $K$ and a Mordell--Weil sieve.
\item The rank is proved by a $(1+i)$-descent over $\mathbb{Q}(\sqrt5,i)$; the class groups of the five number fields that occur ($\mathbb{Q}(i)$, $K$, $K(i)$ and two quartic fields) have class number one, certified unconditionally. A second, independent computation confirms the rank by a $2$-descent combined with the theorem of T. and V. Dokchitser on the $2$-parity conjecture for curves with a rational $2$-isogeny \cite[Cor.~5.8]{DD11}. The two computations of the points use elliptic Chabauty at the primes $3$ and $11$ respectively, with different Mordell--Weil sieves.
\item None of the $16$ points gives a value $t=-y^5/x^4$ with $1-t=z^p/x^4$ for a primitive solution with $p\ge7$: they give $t\in\{0,1\}$, or values of $t$ whose $2$-adic valuation or $p$-th power part has the wrong shape.
\end{enumerate}

The list of the $140$ twists, their local certificates at $2$ and $5$, a separate checker of the certificates and the code of the second implementation are in the deposit (see ``Data and code availability''). Apart from the parametrisation of $X_0(10)$ and the determination of $X_1(\mathbb{Q})$ and $X_2(\mathbb{Q})$ (steps 2 and 3), every step of this proof, including the completeness of the list of twists and the changes of variables that step 2 still needs, is checked in the kernel of Lean 4 (Appendix B).
\end{proof}

\begin{named}{Theorem 3.4}[{= Theorem 1}]
Let $p\ge7$ be prime and $(x,y,z)$ a primitive solution of $x^4+y^5=z^p$, $t=-y^5/x^4$. Then there is a cuspidal automorphic representation $\pi$ of $\mathrm{GL}_2(\mathbb{A}_K)$ of parallel weight $2$ such that $\rho_{h_0(t),\lambda'}\cong r_{\lambda'}(\pi)$ for every finite place $\lambda'$ of $K$.
\end{named}

\begin{proof}
Let $\rho=\rho_{h_0(t),\lambda}:G_K\to\mathrm{GL}_2(K_\lambda)\subset\mathrm{GL}_2(\bar{\mathbb{Q}}_5)$. We check the three conditions of the theorem of Khare and Thorne \cite[Thm.~1.1]{KT17} for the totally real field $K$ and the prime $5$. The theorem places no condition on the ramification of $5$ in $K$; here $5$ ramifies.

\begin{enumerate}
\item \emph{$\rho$ is unramified almost everywhere.} It is unramified outside the primes dividing $10xyz$.
\item \emph{For the place $\lambda\mid5$, $\rho|_{G_{K_\lambda}}$ is de Rham, and $\mathrm{HT}_\tau(\rho)=\{0,1\}$ for both embeddings $\tau:K\to\bar{\mathbb{Q}}_5$.} Indeed $\rho$ is a twist by a character of finite order of the $\lambda$-adic representation of an abelian surface over $K$ with real multiplication by $\mathcal{O}_K$, normalised as in Section 2.1 (Lemma 2.6).
\item \emph{$\bar\rho|_{G_{K(\zeta_5)}}$ is irreducible, and $\bar\rho$ arises from a cuspidal automorphic representation of $\mathrm{GL}_2(\mathbb{A}_K)$ of weight $2$.} By Lemma 3.3, $\bar\rho_{E_t,5}$ is irreducible; by Lemmas 3.1 and 3.2, $\bar\rho_{E_t,5}|_{G_{\mathbb{Q}(\zeta_5)}}$ is absolutely irreducible. By Proposition 2.4 and Definition 2.5, $\bar\rho\cong\bar\rho_{E_t,5}|_{G_K}$, and $K(\zeta_5)=\mathbb{Q}(\zeta_5)$, so $\bar\rho|_{G_{K(\zeta_5)}}$ is absolutely irreducible. The curve $E_t$ is modular \cite{BCDT01}, and by cyclic base change \cite{Lan80} its automorphic representation has a base change to $K$ of parallel weight $2$, which is cuspidal because $\rho_{E_t,5}|_{G_K}$ is irreducible. Its residual representation at $\lambda$ is $\bar\rho_{E_t,5}|_{G_K}\cong\bar\rho$.
\end{enumerate}

By \cite[Thm.~1.1]{KT17}, $\rho\cong r_\lambda(\pi)$ for a cuspidal automorphic representation $\pi$ of $\mathrm{GL}_2(\mathbb{A}_K)$ of weight $2$. The other members of the compatible system have the same Frobenius traces at almost all primes, hence are attached to the same $\pi$.
\end{proof}

\begin{namedrem}{Remark 3.5}
(1) For $p=5$, the theorem of \cite{KT17} also covers residual representations whose projective image is $\mathrm{PGL}_2(\mathbb{F}_5)$ and whose projective kernel cuts out a field containing $\zeta_5$; this case is excluded in \cite[Thm.~3.5.5]{Kis09}. It does not occur here in any case: $\det\bar\rho$ is the cyclotomic character, whose values on $G_K$ lie in $\{\pm1\}=(\mathbb{F}_5^\times)^2$ because $K$ is the quadratic subfield of $\mathbb{Q}(\zeta_5)$, so the projective image of $\bar\rho$ lies in $\mathrm{PSL}_2(\mathbb{F}_5)$. (2) The proof uses $4\mid v_5(t)$ in the class $5\mid x$ (Lemma 3.1) and Lemma 3.3. Both are special to $a=x^2$ in $a^2+b^5=c^p$. For the general signature $(2,5,p)$, modularity was left open in \cite[remark~after~Thm.~4.5]{CGKVT26}; \cite[Thm.~A]{MPV26} now proves it when $1-t$ is not a square in $\mathbb{Q}(\zeta_{20})$. (3) Theorem 1 excludes nothing by itself. Its proof works equally at the exponent-two points $11^4+3^5=122^2$ and $3^4+(-2)^5=7^2$, whose Frey motives are therefore modular too. (4) An alternative descent at solution points only, through transvections at the primes dividing $z$ and the results of Darmon--Merel \cite{DM97}, Poonen \cite{Poo98} and Ivorra \cite{Ivo03} for $x^4+y^5=w^5$ and $x^4+y^5=2w^5$, is possible but not needed.
\end{namedrem}

\section{The conductor at \texorpdfstring{$2$}{2} and at \texorpdfstring{$\sqrt5$}{sqrt(5)}}

We write $n_\mathfrak{q}(\cdot)$ for the conductor exponent at a prime $\mathfrak{q}$ of $K$ and $\mathrm{Sw}_\mathfrak{q}(\cdot)$ for the Swan conductor; for a representation $V$ of a local Galois group, $n(V)=\dim V-\dim V^I+\mathrm{Sw}(V)$. For an elliptic curve over $\mathbb{Q}_2$ with conductor exponent $f$ and additive reduction, $\mathrm{Sw}=f-2$.

\begin{named}{Lemma 4.1}[{The $2$-adic classes}]
Exactly one of $x,y,z$ is even, and the reduction of $E_t$ at $2$ is as follows.
\end{named}

\begin{center}\small
\begin{tabular}{@{}lL{0.25\textwidth}L{0.34\textwidth}l@{}}
\toprule
class & condition & Kodaira type of $E_t$ at $2$ & $f_2(E_t)$, $\mathrm{Sw}_2(E_t)$ \\
\midrule
$Y_1$ & $2\mid y$, $v_2(y)\ge2$ & $I_{10k-12}$, $k=v_2(y)$ (multiplicative) & $1$, $0$ \\
$Y_2$ & $v_2(y)=1$ & $\mathrm{III}^*$ & $3$, $1$ \\
$X_1$ & $2\mid x$, $y\equiv1\pmod4$ & $I_2^*$ & $6$, $4$ \\
$X_3$ & $2\mid x$, $y\equiv3\pmod4$ & $I_3^*$ & $5$, $3$ \\
$Z$ & $2\mid z$ & quadratic twist by $\mathbb{Q}_2(\sqrt{-2})$ of a Tate curve & $6$, $4$ \\
\bottomrule
\end{tabular}
\end{center}

\begin{proof}
If $x$ and $y$ are odd then $x^4+y^5$ is even, and $x,y$ are not both even; so exactly one of $x,y,z$ is even. We use Tate's algorithm in the form of \cite[IV.9.4]{Sil94} and Ogg's formula $f=v(\Delta_{\min})-m+1$ \cite{Sai88}.

\begin{itemize}
\item \emph{Class $Y_1$.} Here $v_2(t)=5k\ge10$, so $E_t$ is integral at $2$ with $v_2(a_4)=5k-6\ge4$, $c_4=1-\tfrac{3t}{4}$ is a unit and $v_2(\Delta)=10k-12>0$: multiplicative reduction, $f=1$.
\item \emph{Class $Y_2$.} Write $y=2y_0$ with $y_0$ odd. Scaling (2.1) by $X=4X'$, $Y=8Y'$ gives the integral model $Y^2=X^3+x^2X^2-8y_0^5X$ with $v_2(\Delta)=10$. The reduction $Y^2=X^3+X^2$ has a cusp at $(0,0)$ and $b_2=4x^2\equiv0$: additive reduction. Then $a_6=0$, $2^3\mid b_8=-2^6y_0^{10}$ and $b_6=0$, so the type is not $\mathrm{II},\mathrm{III},\mathrm{IV}$. The substitution $Y\mapsto Y+X$ gives $a_1=2$, $a_2=x^2-1\equiv0\pmod8$, $a_3=0$, $a_4=-8y_0^5$, $a_6=0$, so $P(T)=T^3+\tfrac{x^2-1}{2}T^2-2y_0^5T\equiv T^3\pmod2$ has a triple root at $0$. The quadratic $Y^2+a_{3,2}Y-a_{6,4}=Y^2$ has a double root, so the type is not $\mathrm{IV}^*$, and $2^4\nmid a_4$: type $\mathrm{III}^*$, $m=8$, $f=10-7=3$.
\item \emph{Classes $X_1$, $X_3$.} Write $x=2^kx_0$ with $k\ge1$ and $x_0$ odd. In (2.1), $a_2=2^{2k+2}x_0^2$, $a_4=-4y^5$, $a_1=a_3=a_6=0$, $v_2(\Delta)=12$ and $v_2(c_4)=6$. The reduction is $Y^2=X^3$ with $b_2\equiv0$: additive; $a_6=0$, $2^3\mid b_8=-16y^{10}$, $b_6=0$. Now $2\mid a_2$, $4\mid a_4$, $8\mid a_6$, and $P(T)=T^3+2^{2k+1}x_0^2T^2-y^5T\equiv T(T+1)^2\pmod2$ has a simple and a double root, so the type is $I_n^*$ with $n\ge1$ and the model is minimal. Translate $X\mapsto X+2$: then $a_2=6+2^{2k+2}x_0^2$, $a_4=4(3-y^5+2^{2k+2}x_0^2)$, $a_6=8(1-y^5+2^{2k+1}x_0^2)$, $a_3=0$. For $n=1$ the quadratic $Y^2-a_{6,4}$ has a double root; translate $Y\mapsto Y+4\beta$ with $\beta\equiv a_{6,4}=\tfrac12(1-y^5)+2^{2k}x_0^2\pmod2$, which makes $a_3=8\beta$ and $2^5\mid a_6$. For $n=2$ the quadratic $a_{2,1}X^2+a_{4,3}X+a_{6,5}$ has $a_{2,1}$ odd and $a_{4,3}=\tfrac12(3-y^5)+2^{2k+1}x_0^2$; it has distinct roots if and only if $a_{4,3}$ is odd, that is, $y\equiv1\pmod4$. Then the type is $I_2^*$, $m=7$, $f=12-6=6$. If $y\equiv3\pmod4$, translate $X$ by $4\gamma$ to move the double root to $0$ (this does not change $a_3$); for $n=3$ the quadratic $Y^2+a_{3,3}Y-a_{6,6}$ has $a_{3,3}=\beta\equiv\tfrac12(1-y^5)\equiv1\pmod2$, so its roots are distinct: type $I_3^*$, $m=8$, $f=12-7=5$.
\item \emph{Class $Z$.} Here $x,y$ are odd and $v_2(z^p)=pv_2(z)\ge7$. In (2.1), $c_4=2^6(x^4+3z^p)$, $c_6=2^9x^2(x^4-9z^p)$ and $v_2(\Delta)=12+pv_2(z)$, so $v_2(j)=6-pv_2(z)<0$: potentially multiplicative reduction. By \cite[V.5.3]{Sil94}, $E_t$ is isomorphic over $\mathbb{Q}_2$ to the quadratic twist of a Tate curve by $\gamma=-c_4/c_6$; since $(x^4+3z^p)/x^4$ and $(x^4-9z^p)/x^4$ are congruent to $1$ modulo $8$, $\gamma\equiv-2$ modulo squares. The character of $\mathbb{Q}_2(\sqrt{-2})/\mathbb{Q}_2$ has conductor exponent $3$, so $f=6$ and $\mathrm{Sw}=4$. \qedhere
\end{itemize}
\end{proof}

The table was also checked with PARI/GP's implementation of Tate's algorithm on $2{,}432$ parameters (all unit parts modulo $2^5$ in each class, several valuations, and $p\in\{7,11,13\}$ in class $Z$), with no mismatch.

\begin{named}{Proposition 4.2}[{Conductor at $2$}]
Let $\chi\in\{1,\chi_5\}$. Then $\mathrm{Sw}_{\mathfrak{q}_2}(h_0(t)\otimes\chi)=\mathrm{Sw}_2(E_t)$, and $n_{\mathfrak{q}_2}(h_0(t)\otimes\chi)$ is $1$ or $2$ in class $Y_1$, $3$ in class $Y_2$, $6$ in class $X_1$, $5$ in class $X_3$, and $6$ in class $Z$. In particular $n_{\mathfrak{q}_2}\le6$ and $n_{\mathfrak{q}_2}\ne4$.
\end{named}

\begin{proof}
Let $P$ be the wild inertia subgroup of $G_{K_{\mathfrak{q}_2}}$. Since $K_{\mathfrak{q}_2}=\mathbb{Q}_4$ is unramified over $\mathbb{Q}_2$, $P$ is also the wild inertia subgroup of $G_{\mathbb{Q}_2}$, with the same upper numbering filtration; so Swan conductors of representations of $G_{\mathbb{Q}_2}$ do not change on restriction to $G_{K_{\mathfrak{q}_2}}$, and $\chi_5$, which is unramified at $2$, does not change them. The groups $\rho_{h_0(t),\lambda}(P)$ and $\rho_{E_t,5}(P)$ are finite $2$-groups, because the kernel of reduction on $\mathrm{GL}_2(\mathcal{O}_{K_\lambda})$ is pro-$5$. By Proposition 2.4 the reductions modulo $\lambda$ of $\rho_{h_0(t),\lambda}|_P$ and $\rho_{E_t,5}|_P$ have isomorphic semisimplifications; as $P$ acts through finite groups of order prime to $5$, these restrictions are semisimple and the two $\lambda$-adic representations of $P$ are isomorphic. The Swan conductor depends only on the restriction to $P$ with its filtration, so $\mathrm{Sw}_{\mathfrak{q}_2}(h_0(t))=\mathrm{Sw}_2(E_t)$; the values follow from Lemma 4.1. The determinant of $\rho_{h_0(t),\lambda}|_P$ is a character of $2$-power order with trivial reduction, hence trivial; so if $\mathrm{Sw}>0$ then $V^P=0$ and $n=2+\mathrm{Sw}$. In class $Y_1$, $\mathrm{Sw}=0$ gives $n\le2$, and $n\ge1$ because $\bar\rho_{E_t,5}$ is ramified at $2$, as $5\nmid v_2(\Delta_{\min})=10k-12$.
\end{proof}

\begin{named}{Lemma 4.3}[{The $5$-adic classes and the Swan conductor at $\sqrt5$}]
Let $\beta=\sqrt{1-t}$, $L=\mathbb{Q}_5(\beta)$ and $\zeta=(1+\beta)/(1-\beta)$. In each of the four classes (A) $5\mid y$, (B) $5\mid x$, (C) $5\mid z$, (D) $5\nmid xyz$ we have $\mathrm{Sw}_v(h(t)\otimes\chi)=\sigma(t)\in\{0,1\}$ for every character $\chi$ of $\mathrm{Gal}(F/K)$, where $\sigma(t)=0$ in classes (B) and (C); in class (A), $\sigma(t)=0$ if and only if $x^4\equiv6\pmod{25}$; in class (D), $\sigma(t)=0$ if and only if $\zeta\in(L^\times)^5$.
\end{named}

\begin{proof}
(i) \emph{A model modulo $2$.} By \cite[Prop.~7.28]{GPV} (see \cite[(23)]{PVT}), $h(t)\cong H((\tfrac15,\tfrac45),(\tfrac14,\tfrac34)\mid1/t)$, and by \cite[Thm.~11.3]{GPV} with $\ell=2$ this is congruent modulo every prime above $2$, over $F$, to $H((\tfrac15,\tfrac45),(1,1)\mid1/t)$, which is a rank-two piece of the Jacobian $J$ of $C_5^+(1/t)$, where $C_5^+(s):Y^2=(X+2)(X^5-5X^3+5X+2-4s)$ \cite[Prop.~3.1]{PVT}, \cite[Cor.~A.5]{GP24}. This is the argument of \cite[Lemma~5.4]{PVT}.

(ii) \emph{Transfer.} $F$ is tamely ramified over $K$ at $v$, so the wild inertia group $P_v$ of $K_v$ lies in $G_F$. Its image in any $\lambda'$-adic realisation with $\lambda'\nmid5$ is a finite $5$-group, on which quadratic characters are trivial. By Brauer theory applied modulo $2$, $\rho_{h(t)}|_{P_v}$ is isomorphic to the restriction of the rank-two piece of $J$. Let $\sigma(t)=\mathrm{Sw}_{\mathbb{Q}_5}(V_\ell J)$ for $\ell\ne5$. Since $K_v/\mathbb{Q}_5$ is tamely ramified with $e=2$, upper breaks are multiplied by $2$, so $\mathrm{Sw}_{K_v}(V_\ell J|_{G_{K_v}})=2\sigma(t)$; for $\ell$ split in $K$, $V_\ell J|_{G_{K_v}}$ is the sum of two pieces conjugate by an element of $G_{\mathbb{Q}_5}\smallsetminus G_{K_v}$, which have equal Swan conductors. Hence $\mathrm{Sw}_v(h(t)\otimes\chi)=\sigma(t)$.

(iii) \emph{Kummer theory.} With $X=u+u^{-1}$ one has $X^5-5X^3+5X=u^5+u^{-5}$, so the roots of the quintic factor are $u+u^{-1}$ with $u^5=\zeta^{\pm1}$, where $\zeta+\zeta^{-1}=4/t-2$; the root $-2$ is rational. So the splitting field lies in $M(\zeta^{1/5})$ with $M=L(\zeta_5)$, and $e(M/\mathbb{Q}_5)=4$ in every class. The group $P_5$ acts on $V_\ell J$ as on $\mathbb{Q}_\ell[\text{roots of the quintic}]$ minus the trivial representation \cite{DDMM23}. If $c=v_M(\zeta-1)$, after multiplying $\zeta$ by fifth powers to maximise it, satisfies $c<5$ and $5\nmid c$, then $M(\zeta^{1/5})/M$ is totally ramified with break $5-c$, and its four non-trivial characters have upper break $(5-c)/4$ over $\mathbb{Q}_5$, so $\sigma(t)=5-c$; if $\zeta\in(M^\times)^5$ then $\sigma(t)=0$. In classes (A) and (D), $1-t$ is a unit, $L/\mathbb{Q}_5$ is unramified, and $\zeta$ is a unit times a fifth power (in (A), $\zeta=(1+\beta)^2/t$ with $v_5(t)=5v_5(y)$); removing the Teichm\"uller part we may take $\zeta\in1+5\mathcal{O}_L$, so $c\ge v_M(5)=4$ and $\sigma(t)\le1$, with $\sigma(t)=0$ if and only if $\zeta$ is a fifth power in $L$. In class (A), $\zeta\equiv4/t=-4x^4/y^5$ modulo $1+25\mathbb{Z}_5$, so $\sigma(t)=0$ if and only if $-4x^4\equiv1\pmod{25}$, that is, $x^4\equiv6\pmod{25}$. In class (B), $v_5(\beta)=-2v_5(x)$ and $-\zeta=(1+\beta^{-1})/(1-\beta^{-1})\in1+25\mathcal{O}_L$ with $L$ unramified, a fifth power: $\sigma(t)=0$. In class (C), $v_5(\beta)=\tfrac{p}{2}v_5(z)\ge\tfrac72$ and $\zeta=1+2\beta/(1-\beta)$: if $L$ is unramified then $\zeta\in1+25\mathcal{O}_L$, and if $L$ is ramified then $\zeta\in1+\mathfrak{m}_L^3=(1+\mathfrak{m}_L)^5$. In both cases $\sigma(t)=0$.
\end{proof}

\begin{named}{Proposition 4.4}[{Conductor at $\sqrt5$}]
For every character $\chi$ of $\mathrm{Gal}(F/K)$, $n_v(h(t)\otimes\chi)\le2+\sigma(t)\le3$, with $n_v=3$ exactly when $\sigma(t)=1$.
\end{named}

\begin{proof}
$n_v=(2-\dim V^{I_v})+\mathrm{Sw}_v$, and Lemma 4.3. If $\sigma(t)=1$, then $P_v$ acts non-trivially with trivial determinant, so $V^{P_v}=0$ and $n_v=3$.
\end{proof}

\begin{named}{Corollary 4.5}[{The level}]
Let $p\ge7$, let $\mathfrak{p}$ be a prime of $K$ above $p$, and let $\chi\in\{1,\chi_5\}$. The Artin conductor of $\bar\rho_{h_0(t)\otimes\chi,\mathfrak{p}}$ away from $p$ is $2^a(\sqrt5)^b$ with $a\le6$, $a\ne4$, and $b\le3$. More precisely, $a$ equals the value of Proposition 4.2 in the classes $Y_2$, $X_1$, $X_3$, $Z$, and $a\le2$ in class $Y_1$; and $b=3$ if $\sigma(t)=1$, $b\le2$ otherwise. Hence the level obtained by level lowering divides $2^6(\sqrt5)^3$: it is one of the $28$ levels $2^a(\sqrt5)^b$, $0\le a\le6$, $0\le b\le3$.
\end{named}

\begin{proof}
For $\mathfrak{q}\in\{\mathfrak{q}_2,v\}$ the wild inertia group acts through a finite group of order prime to $p$, so the Swan conductor of $\bar\rho_{\cdot,\mathfrak{p}}$ equals that of $\rho_{\cdot,\mathfrak{p}}$, which equals that of $\rho_{\cdot,\lambda'}$ for every $\lambda'\nmid\mathfrak{q}$; and $n(\bar\rho)\le n(\rho)$, with equality when the Swan conductor is positive, since then $\bar V^P=0$. Combine Propositions 4.2 and 4.4. Away from $2$, $5$ and $p$, $\bar\rho_{h_0(t),\mathfrak{p}}$ is unramified by Lemma 2.7.
\end{proof}

\begin{namedrem}{Remark 4.6}
(1) \emph{Other normalisations.} For $\chi\in\{\chi_{-1},\chi_5\chi_{-1}\}$ the restriction of $\chi$ to $G_{K_{\mathfrak{q}_2}}$ is the character of $\mathbb{Q}_4(i)/\mathbb{Q}_4$, which has conductor exponent $2$, that is, upper break $1$. The conductor exponents at $2$ of $E_t\otimes\chi_{-1}$ are $4$, $4$, $6$, $5$ and $6$ in the classes $Y_1$, $Y_2$, $X_1$, $X_3$, $Z$. For $Y_1$ and $Z$ this follows from the Tate-curve description. In $Y_2$, $X_1$ and $X_3$ the $j$-invariant is integral at $2$, so $E_t$ has potentially good reduction there, and the wild inertia group acts on $V_5(E_t)$ through a non-trivial finite $2$-group in $\mathrm{SL}_2$. Its last non-trivial upper ramification group contains $-1$, the only element of order $2$ in $\mathrm{SL}_2$; so $V_5(E_t)$ has a single upper break, $\mathrm{Sw}_2(E_t)/2=\tfrac12$, $2$, $\tfrac32$ (Lemma 4.1). As this is not $1$, the twist has the single break $\max(\mathrm{Sw}_2(E_t)/2,1)$ and no inertia invariants, which gives $4$, $6$, $5$; a direct computation gives the same values. So the $28$ levels contain the level of every normalisation $h_0\otimes\chi$, $\chi\in\mathrm{Gal}(F/K)^\vee$. (2) \emph{Literature.} \cite[Cor.~4.8]{CVT25}, restated as \cite[Prop.~5.6]{CGKVT26}, determine the conductor at $2$ of a quadratic twist of the $(2,r,p)$ Frey hyperelliptic Jacobian when $v_2(b^r)\ge6$, which for $a=x^2$ is our class $Y_1$; the value $2$ is consistent with Proposition 4.2. The other classes are not treated there. \cite[Cor.~6.7]{CGVT25}, restated as \cite[Thm.~5.5]{CGKVT26}, compute by cluster pictures the conductor exponent at $\sqrt5$: $2$ or $3$ if $5\nmid z$, according as the quintic factor is reducible or irreducible over $\mathbb{Q}_5$, and $2$ if $5\mid z$. On $1{,}295$ sampled parameters in the classes (A), (B), (D) the quintic factor is irreducible over $\mathbb{Q}_5$ exactly when $\sigma(t)=1$, in agreement with Proposition 4.4. (3) \emph{A control.} The non-primitive solution $32^4+16^5=8^7$ has $t=-1$, with $v_2(t)=0$ and $v_2(1-t)=1$, so it lies in no $2$-adic class; its conductor exponent at $2$ is $7$, and its Frey motive is a newform of level $2^7(\sqrt5)^3$, outside the $28$ levels (Appendix A.3).
\end{namedrem}

\section{Irreducibility}

Throughout this section $p\ge7$, $(x,y,z)$ is a primitive solution, $\mathfrak{p}$ is a prime of $K$ above $p$, and $\bar\rho=\bar\rho_{h_0(t),\mathfrak{p}}$. Twisting by a character does not change irreducibility, so we may and do compute with $J=J_{x,y}$ where this is convenient. By Lemma 2.6, $h_0(t)$ is the twist of $J$ by $\chi_5\theta_2=\chi_{-(5+\sqrt5)}$, and $-(5+\sqrt5)=-2\varphi\sqrt5$; so the twisting character is one of the quadratic characters of the ray class group $\mathrm{Cl}_\mathfrak{m}$ below, and the reducible types of Lemma 5.2 are the same for $J$ as for $h_0(t)$.

\subsection{Local data}

\begin{named}{Lemma 5.1}[{The sign at multiplicative primes}]
Let $\mathfrak{l}\mid z$ be a prime of $K$ with $\mathfrak{l}\nmid10p$. Then $\bar\rho_{J,\mathfrak{p}}(\mathrm{Frob}_\mathfrak{l})$ has eigenvalues $\{\varepsilon_\mathfrak{l},\varepsilon_\mathfrak{l}N\mathfrak{l}\}$ with $\varepsilon_\mathfrak{l}=\big(\tfrac{(5+\sqrt5)/2}{\mathfrak{l}}\big)=\chi_{\varphi\sqrt5}(\mathfrak{l})$, the character of $K(\sqrt{\varphi\sqrt5})=\mathbb{Q}(\zeta_{20})^+$. Equivalently, $\varepsilon_\mathfrak{l}=-1$ if $\ell$ is inert in $K$, and for split $\ell$, $\varepsilon_\mathfrak{l}=1$ if and only if $\ell\equiv\pm1\pmod{20}$.
\end{named}

\begin{proof}
At $t=1$ the quintic is $f_1=(X+2)(X^2-X-1)^2$, with nodes at $X=\varphi$ and $X=\varphi'$. At the node $X=\varphi$ the branches are $Y=\pm\sqrt5\sqrt{\varphi+2}\,(X-\varphi)$, and $\varphi+2=(5+\sqrt5)/2$; the node at $\varphi'$ gives the same sign because $(\varphi+2)(\varphi'+2)=5$ is a square in $K$. So the toric part is split if and only if $\varepsilon_\mathfrak{l}=1$, and the Tate parametrisation, with determinant the cyclotomic character, gives the eigenvalues.
\end{proof}

Let $\mathfrak{m}=2^3(\sqrt5)\infty_1\infty_2$. The ray class group $\mathrm{Cl}_\mathfrak{m}$ of $K$ is the quotient of $(\mathcal{O}_K/8)^\times\times(\mathcal{O}_K/\sqrt5)^\times\times\{\pm1\}^2$, of order $768$, by the image of $\mathcal{O}_K^\times=\langle-1,\varphi\rangle$, of order $24$ (the class number of $K$ is $1$). Hence $\mathrm{Cl}_\mathfrak{m}\cong\mathbb{Z}/4\times(\mathbb{Z}/2)^3$. Its $15$ non-trivial quadratic characters are the $\chi_d$ with $d\in\langle-1,\varphi,2,\sqrt5\rangle\smallsetminus\{1\}$, and its $16$ characters of order $4$ all have square $\varepsilon=\chi_{\varphi\sqrt5}$.

\begin{named}{Lemma 5.2}[{Reducible types}]
Suppose $\bar\rho$ is reducible. Then $\bar\rho^{\mathrm{ss}}\cong\theta\oplus\theta^{-1}\chi_p$ for a character $\theta$ of $\mathrm{Cl}_\mathfrak{m}$. Moreover, for every prime $\mathfrak{l}\nmid10p$ of $K$ above $\ell$:
\begin{enumerate}
\item if $\mathfrak{l}\nmid z$, then $a_\mathfrak{l}(h_0(t))\equiv\theta(\mathfrak{l})+N\mathfrak{l}\,\theta(\mathfrak{l})^{-1}$ modulo a prime above $\mathfrak{p}$ of $K(i)$, so $p$ divides the nonzero integer $N_{K(i)/\mathbb{Q}}\big(a_\mathfrak{l}-\theta(\mathfrak{l})-N\mathfrak{l}\,\theta(\mathfrak{l})^{-1}\big)$;
\item if $\mathfrak{l}\mid z$, then either $\theta(\mathfrak{l})=\epsilon$, where $\{\epsilon,\epsilon N\mathfrak{l}\}$ are the eigenvalues of $\bar\rho(\mathrm{Frob}_\mathfrak{l})$ (Lemma 2.7(4); for $J$ the sign is given by Lemma 5.1), or $p\mid(N\mathfrak{l}+1)(N\mathfrak{l}^2+1)$.
\end{enumerate}
\end{named}

\begin{proof}
Write $\bar\rho^{\mathrm{ss}}=\theta\oplus\theta'$ with $\theta\theta'=\chi_p$. At a place $w\nmid p$, $\theta'$ and $\theta$ have the same conductor, the Swan part depends only on $\bar\rho^{\mathrm{ss}}$, and the tame part can only grow in a non-split extension; so $2a_w(\theta)\le a_w(\bar\rho)$, and Corollary 4.5 gives $a_2(\theta)\le3$ and $a_{\sqrt5}(\theta)\le1$. At $\mathfrak{l}\mid z$ the characters are unramified (Lemma 2.7(4)), and at the other $\mathfrak{l}\nmid10p$ too (Lemma 2.7(1)--(3)). At a prime $\mathfrak{P}\mid p$, Raynaud's theorem \cite{Ray74} (the abelian surface is semistable at $\mathfrak{P}$ and $e(\mathfrak{P}/p)=1<p-1$) shows that $\theta|_{I_\mathfrak{P}}$ is $1$ or $\omega$ when $p$ splits in $K$, and a product of fundamental characters with exponents $0$ and $1$ in general. If $\theta$ is unramified at every $\mathfrak{P}\mid p$, then $\theta$ is a character of $\mathrm{Cl}_\mathfrak{m}$; if $\theta|_{I_\mathfrak{P}}=\omega$ at every $\mathfrak{P}$, exchange $\theta$ and $\theta'$. In the remaining \emph{mixed} case, evaluate the idele class character $\theta$ on the global unit $\varphi$: its components at $2$, $\sqrt5$ and the real places have order dividing $12$, the exponent of $(\mathcal{O}_K/8)^\times\times(\mathcal{O}_K/\sqrt5)^\times\times\{\pm1\}^2$, its components at the other primes not above $p$ are trivial on units, and its component at a prime above $p$ is given on units by a power of the reduction map. This gives $\varphi^{12}\equiv1\pmod{\mathfrak{P}}$ for a prime $\mathfrak{P}\mid p$; but $N_{K/\mathbb{Q}}(\varphi^{12}-1)=N(160+72\sqrt5)=-2^6\cdot5$, which is impossible for $p\ge7$. The congruences (1) and (2) follow by comparing traces; in (1) the norm is nonzero because $|a_\mathfrak{l}|\le2\sqrt{N\mathfrak{l}}<N\mathfrak{l}+1$ if $\theta(\mathfrak{l})=\pm1$, and the imaginary part is $\pm(N\mathfrak{l}-1)\ne0$ if $\theta(\mathfrak{l})=\pm i$.
\end{proof}

\subsection{Irreducibility under \texorpdfstring{$3\nmid z$}{3 not dividing z}}

\begin{named}{Proposition 5.3}[{computed}]
If $3\nmid z$, then $\bar\rho_{h_0(t),\mathfrak{p}}$ is irreducible for every prime $p\ge7$ and every $\mathfrak{p}\mid p$.
\end{named}

\begin{proof}
By Lemma 5.2, a reducible $\bar\rho$ is of one of $32$ types $\theta\in\mathrm{Cl}_\mathfrak{m}^\vee$. For each type and each prime $\ell\le400$, $\ell\ne2,5$, we list the primes $p\ge7$ that satisfy conditions (1) and (2) of Lemma 5.2 for at least one of the possible local data of a solution at $\ell$ (Lemma 2.7: the generic fibres $t\bmod\ell$, the degenerate fibres with $\ell\mid y$ or $\ell\mid x$, and $\ell\mid z$); at $\ell=3$ the case $3\mid z$ is omitted. The convention $p=\ell$ is always allowed. The intersection over $\ell$ is empty for every type. The binding type is the Eisenstein type of the trivial solutions $(\pm1,-1,0)$ at $t=1$ (for $J$ it is $\theta=\varepsilon$); it needs $3\mid z$ for every $p\ge7$. The traces at $76$ primes $3\le\ell\le397$ ($34{,}434$ fibres) and the intersection were computed by three independent implementations, two in PARI/GP with different defining polynomials for $K$ and one in Python without PARI; they agree type by type (Appendix A.4). Four auxiliary primes already suffice: $(3)$, the two primes above $11$, and $(13)$. For these four primes a Lean 4 proof checks in the kernel that no type satisfies conditions (1) and (2) for any prime $p\ge7$; it recomputes the Frobenius data of all fibres at $3$, $11$ and $13$ by point counting, and it checks the structure of $\mathrm{Cl}_\mathfrak{m}$ and the norm of $\varphi^{12}-1$. Lemma 5.2, applied to $J$, enters as a named hypothesis (Appendix B).
\end{proof}

At $p=11$ the side condition is not needed, by a global argument (Proposition 8.1).

\begin{named}{Lemma 5.4}
If $\bar\rho$ is irreducible, then $\bar\rho|_{G_{K(\zeta_p)}}$ is absolutely irreducible.
\end{named}

\begin{proof}
Complex conjugations have determinant $-1$, so $\bar\rho$ is odd; an irreducible odd two-dimensional representation over a finite field of odd characteristic is absolutely irreducible, since an element with the two distinct eigenvalues $1,-1$ in the base field cannot lie in a non-split Cartan subgroup. Suppose $\bar\rho|_{G_{K(\zeta_p)}}$ is absolutely reducible. As $K(\zeta_p)/K$ is cyclic, Clifford theory gives $\bar\rho\otimes\bar{\mathbb{F}}_p\cong\mathrm{Ind}_L^K\psi$, where $L=K(\sqrt{p^*})$, $p^*=(-1)^{(p-1)/2}p$, is the quadratic subextension of $K(\zeta_p)/K$; $L/K$ is ramified at every $\mathfrak{P}\mid p$. The projective image of $\bar\rho$ is then dihedral of order $2n$ with $p\nmid 2n$, and $\chi_{L/K}$ is the composite of $\bar\rho$ with the projection onto the quotient of order $2$. Let $\mathfrak{P}\mid p$. By Raynaud's theorem the semisimplification of $\bar\rho|_{I_\mathfrak{P}}$ is $\psi_1\oplus\psi_2$, where $\psi_1,\psi_2$ are products of fundamental characters of some level $k$ with exponents in $\{0,1\}$ and $\psi_1\psi_2=\omega$. Writing $\psi_1=\omega_k^a$, $\psi_2=\omega_k^b$, the base-$p$ digits of $a$ and $b$ lie in $\{0,1\}$ and $a+b\equiv1+p+\dots+p^{k-1}\pmod{p^k-1}$, so in each position exactly one of $a,b$ has digit $1$. (Indeed $0\le a+b\le2(p^k-1)/(p-1)<p^k-1$, so $a+b=(p^k-1)/(p-1)$, and the addition has no carries.) Hence $a-b$ has all digits $\pm1$, so $0<|a-b|\le(p^k-1)/(p-1)<(p^k-1)/2$, and $a-b$ is congruent modulo $p^k-1$ neither to $0$ nor to $(p^k-1)/2$. So $\psi_1/\psi_2$ has order greater than $2$, and the projective image of $I_\mathfrak{P}$, which is cyclic because its order is prime to $p$, contains an element of order greater than $2$. In a dihedral group every element outside the cyclic subgroup of index $2$ has order $2$, so a cyclic subgroup with an element of order greater than $2$ lies in that cyclic subgroup. Hence $\chi_{L/K}$ is trivial on $I_\mathfrak{P}$, a contradiction.
\end{proof}

\section{Level lowering and the elimination}

\subsection{Level lowering}

\begin{named}{Theorem 6.1}[{Level lowering; \cite{Fuj06}, \cite{Jar04}, \cite{Raj01}, \cite{BD14}}]
Let $K$ be a totally real field, $p\ge5$ a prime unramified in $K$, and $\bar\rho:G_K\to\mathrm{GL}_2(\bar{\mathbb{F}}_p)$ continuous with cyclotomic determinant. Suppose that $\bar\rho\cong\bar\rho_{g,\mathfrak{P}}$ for a Hilbert newform $g$ of parallel weight $2$, that $\bar\rho|_{G_{K(\zeta_p)}}$ is absolutely irreducible, and that $\bar\rho|_{G_{K_\mathfrak{P}}}$ is finite flat for every $\mathfrak{P}\mid p$. Then $\bar\rho\cong\bar\rho_{f,\mathfrak{P}'}$ for a Hilbert newform $f$ of parallel weight $2$, trivial character and level equal to the prime-to-$p$ Artin conductor of $\bar\rho$.
\end{named}

For elliptic curves this is \cite[Thm.~7]{FS15}; for the representations of abelian varieties of $\mathrm{GL}_2$-type used in Darmon's program see \cite{BCDF25a}.

\begin{named}{Proposition 6.2}
Let $p\ge7$, $(x,y,z)$ a primitive solution and $\mathfrak{p}\mid p$ a prime of $K$ such that $\bar\rho=\bar\rho_{h_0(t),\mathfrak{p}}$ is irreducible. Then there are a Hilbert newform $f$ over $K$ of parallel weight $2$, trivial character and level $\mathfrak{N}\mid2^6(\sqrt5)^3$, and a prime $\mathfrak{P}\mid p$ of its Hecke field, such that $\bar\rho\cong\bar\rho_{f,\mathfrak{P}}$ (after fixing an embedding $\mathcal{O}_K/\mathfrak{p}\hookrightarrow\mathcal{O}_f/\mathfrak{P}$).
\end{named}

\begin{proof}
By Theorem 1, $\bar\rho$ is modular of parallel weight $2$. By Lemma 5.4, $\bar\rho|_{G_{K(\zeta_p)}}$ is absolutely irreducible. At $\mathfrak{P}\mid p$ with $\mathfrak{P}\nmid z$ the abelian surface has good reduction, so $\bar\rho$ is finite flat; at $\mathfrak{P}\mid z$ it has multiplicative reduction with Tate parameter of valuation divisible by $p$, so $\bar\rho$ is again finite flat. By Lemma 2.7, $\bar\rho$ is unramified at every prime $\mathfrak{l}\nmid10p$, and by Corollary 4.5 its conductor at $2$ and at $\sqrt5$ divides $2^6(\sqrt5)^3$. Apply Theorem 6.1.
\end{proof}

\subsection{The Hilbert newforms of the \texorpdfstring{$28$}{28} levels}

Let $B$ be the quaternion algebra over $K$ ramified exactly at the two real places; $B\cong(-1,-1)_K$. The icosian ring $\mathbb{I}$, the $\mathcal{O}_K$-span of the $120$ unit icosians, is a maximal order of $B$ of class number one, and $\mathbb{I}^\times$ is the binary icosahedral group of order $120$. For $\mathfrak{N}=2^a(\sqrt5)^b$, which is prime to the discriminant of $B$, the Eichler orders of level $\mathfrak{N}$ in $\mathbb{I}$ correspond to $\mathbb{P}^1(\mathcal{O}_K/\mathfrak{N})$, and the Brandt module $M(\mathfrak{N})$ is the space of functions on $\mathbb{I}^\times\backslash\mathbb{P}^1(\mathcal{O}_K/\mathfrak{N})$, with Hecke operators $T_\mathfrak{q}$ ($\mathfrak{q}\nmid\mathfrak{N}$) given by the $N\mathfrak{q}+1$ classes of elements of $\mathbb{I}$ of reduced norm a totally positive generator of $\mathfrak{q}$, and Atkin--Lehner operators $W_2$ and $W_{\sqrt5}$. By the Jacquet--Langlands correspondence, the space $S_2(\mathfrak{N})$ of Hilbert cusp forms of parallel weight $2$ and level $\mathfrak{N}$ is isomorphic, as a Hecke module, to $M(\mathfrak{N})$ modulo the constant functions \cite{Dem05}; so $\dim S_2(\mathfrak{N})=h(\mathfrak{N})-1$, where $h(\mathfrak{N})$ is the number of classes. The new subspace is cut out by the degeneracy maps, and its dimension equals the value $\sum_{\mathfrak{m}\mid\mathfrak{N}}\beta(\mathfrak{N}/\mathfrak{m})\dim S_2(\mathfrak{m})$ with $\beta(\mathfrak{q})=-2$, $\beta(\mathfrak{q}^2)=1$ and $\beta(\mathfrak{q}^k)=0$ for $k\ge3$.

Six of the $28$ levels ($1$, $\sqrt5$, $\sqrt5^2$, $2$, $2\sqrt5$, $2^2$) have $h(\mathfrak{N})=1$ and no cusp forms. Table 3 lists the other $22$. We call two newforms equivalent if their Hecke eigenvalues at the eight primes $(3)$, $\mathfrak{q}_{11}$, $\mathfrak{q}_{11}'$, $\mathfrak{q}_{19}$, $\mathfrak{q}_{19}'$, $\mathfrak{q}_{29}$, $\mathfrak{q}_{29}'$, $\mathfrak{q}_{31}$ are Galois conjugate, and we refer to an equivalence class as a \emph{class} $(\mathfrak{N};n)$, where $n$ is its index in our enumeration. Galois orbits are contained in classes; at the eigenvalues of the $72$ primes of norm at most $400$ prime to $10$, one class at $2^6\sqrt5^3$ (of size $8$) splits into two Galois orbits of size $4$, so the number of Galois orbits may exceed the number of classes. Nothing below depends on this.

\begin{table}[!htb]
\centering
\emph{Table 3. The levels with cusp forms.}\\*[3pt]
\small
\begin{tabular}{@{}lrrrr@{}}
\toprule
level $\mathfrak{N}$ & $h(\mathfrak{N})$ & $\dim S_2$ & new dimension & classes \\
\midrule
$\sqrt5^3$ & 3 & 2 & 2 & 1 \\
$2\sqrt5^2$ & 3 & 2 & 2 & 2 \\
$2\sqrt5^3$ & 13 & 12 & 4 & 2 \\
$2^2\sqrt5$ & 2 & 1 & 1 & 1 \\
$2^2\sqrt5^2$ & 10 & 9 & 3 & 2 \\
$2^2\sqrt5^3$ & 50 & 49 & 18 & 8 \\
$2^3$ & 2 & 1 & 1 & 1 \\
$2^3\sqrt5$ & 8 & 7 & 3 & 3 \\
$2^3\sqrt5^2$ & 40 & 39 & 14 & 14 \\
$2^3\sqrt5^3$ & 200 & 199 & 72 & 30 \\
$2^4$ & 6 & 5 & 3 & 3 \\
$2^4\sqrt5$ & 32 & 31 & 12 & 12 \\
$2^4\sqrt5^2$ & 160 & 159 & 57 & 54 \\
$2^4\sqrt5^3$ & 800 & 799 & 288 & 123 \\
$2^5$ & 22 & 21 & 12 & 11 \\
$2^5\sqrt5$ & 128 & 127 & 48 & 38 \\
$2^5\sqrt5^2$ & 640 & 639 & 228 & 125 \\
$2^5\sqrt5^3$ & 3200 & 3199 & 1152 & 178 \\
$2^6$ & 86 & 85 & 48 & 39 \\
$2^6\sqrt5$ & 512 & 511 & 192 & 128 \\
$2^6\sqrt5^2$ & 2560 & 2559 & 912 & 457 \\
$2^6\sqrt5^3$ & 12800 & 12799 & 4608 & 596 \\
total &  &  & 7680 & 1828 \\
\bottomrule
\end{tabular}
\end{table}

The new dimensions computed from the degeneracy maps agree with the formula at all $28$ levels.

\subsection{The tests}

For a prime $\mathfrak{q}\nmid10$ of $K$ let $A(\mathfrak{q})\subset\mathcal{O}_K$ be the set of traces $a_\mathfrak{q}(h_0(t))$ over all $t$ in the residue field of $\mathfrak{q}$ other than $0,1$, together with the traces of the degenerate fibres of Lemma 2.7(2) and (3) for every unit part of $t$ at $\mathfrak{q}$. These sets were computed for all $72$ primes of norm at most $400$ (Appendix A.2). Let $f$ be a newform at one of the $28$ levels, and suppose that $\bar\rho_{h_0(t),\mathfrak{p}}\cong\bar\rho_{f,\mathfrak{P}}$ for a primitive solution, as in Proposition 6.2. For $\mathfrak{q}\nmid10p$ we have, by Lemma 2.7,
\begin{equation*}
a_\mathfrak{q}(f)\equiv a\pmod{\mathfrak{P}}\ \text{ for some } a\in A(\mathfrak{q}),\qquad\text{or}\qquad a_\mathfrak{q}(f)\equiv\pm(N\mathfrak{q}+1)\pmod{\mathfrak{P}}. \tag{6.1}
\end{equation*}

The \emph{per-prime test} uses (6.1) prime by prime: $p$ must divide $B_\mathfrak{q}(f)=N\mathfrak{q}\prod_{a}N\big(a_\mathfrak{q}(f)-a\big)$, the product over $a\in A(\mathfrak{q})\cup\{\pm(N\mathfrak{q}+1)\}$ of the norms from the compositum of $K$ and the Hecke field of $f$ to $\mathbb{Q}$. The factor $N\mathfrak{q}$ accounts for $\mathfrak{q}\mid p$. Because a solution has rational $t$ and a single $\mathfrak{p}$, (6.1) can be used jointly at the two primes above a split $\ell$.

\begin{named}{Lemma 6.3}[{Same $t$, same $\mathfrak{p}$}]
In the situation of (6.1), suppose $p$ splits in $K$. Let $r_1\in\mathbb{F}_p$ be the image of $\varphi$ under $\mathcal{O}_K\to\mathcal{O}_K/\mathfrak{p}=\mathbb{F}_p$ and $r_2=1-r_1$. Then for every split prime $\ell\nmid10p$, $\ell\mathcal{O}_K=\mathfrak{q}\mathfrak{q}'$, either there is $u+w\varphi\in A(\mathfrak{q})$ with $a_\mathfrak{q}(f)\equiv u+wr_1$ and $a_{\mathfrak{q}'}(f)\equiv u+wr_2\pmod{\mathfrak{P}}$, or $a_\mathfrak{q}(f)\equiv\pm(\ell+1)$ and $a_{\mathfrak{q}'}(f)\equiv\pm(\ell+1)\pmod{\mathfrak{P}}$ with independent signs.
\end{named}

\begin{proof}
Since $t\in\mathbb{Q}$, its reductions modulo $\mathfrak{q}$ and $\mathfrak{q}'$ are the same element of $\mathbb{F}_\ell$, and the same holds for the unit part of $t$ when $\ell$ divides the numerator or the denominator of $t$. If $\ell\nmid xyz$, Lemma 2.8(3) gives $a_{\mathfrak{q}'}(h_0(t))=\sigma(a_\mathfrak{q}(h_0(t)))$; the same holds in the degenerate cases of Lemma 2.7(2), (3), where the special fibres at $\mathfrak{q}$ and $\mathfrak{q}'$ are the reductions of one curve over $\mathbb{Q}$. If $\ell\mid z$, Lemma 2.7(4) gives the second alternative. The isomorphism $\bar\rho_{h_0(t),\mathfrak{p}}\cong\bar\rho_{f,\mathfrak{P}}$ is a single isomorphism of representations of $G_K$, so taking traces at $\mathrm{Frob}_\mathfrak{q}$ and $\mathrm{Frob}_{\mathfrak{q}'}$ uses the same reduction map $\mathcal{O}_K\to\mathcal{O}_K/\mathfrak{p}$ at both primes. Finally $\varphi\mapsto r_1$ and $\sigma(u+w\varphi)=(u+w)-w\varphi\mapsto u+wr_2$.
\end{proof}

\begin{named}{Lemma 6.4}[{Same $t$ for inert $p$}]
In the situation of (6.1), suppose $p$ is inert in $K$, so $\mathcal{O}_K/\mathfrak{p}=\mathbb{F}_{p^2}$ and $\sigma$ induces $x\mapsto x^p$ on it. Fix the embedding $\iota:\mathbb{F}_{p^2}\hookrightarrow\mathcal{O}_f/\mathfrak{P}$ of Proposition 6.2. Then for every split prime $\ell\nmid10p$ either $a_\mathfrak{q}(f)\equiv\iota(\bar a)$ and $a_{\mathfrak{q}'}(f)\equiv\iota(\bar a)^p\pmod{\mathfrak{P}}$ for some $a\in A(\mathfrak{q})$, or the second alternative of Lemma 6.3 holds; and for every inert $\ell\nmid10p$, $a_{(\ell)}(f)\equiv\iota(\bar a)$ for some $a\in A((\ell))\cup\{\pm(\ell^2+1)\}$, with the same $\iota$ for all $\ell$.
\end{named}

\begin{proof}
As for Lemma 6.3, with $\overline{\sigma(a)}=\bar a^p$ in $\mathbb{F}_{p^2}$.
\end{proof}

\subsection{The result of the elimination}

\begin{named}{Proposition 6.5}[{computed}]
Let $p\ge7$ be prime, $(x,y,z)$ a primitive solution, and $f$, $\mathfrak{P}$ as in Proposition 6.2.
\begin{enumerate}
\item If $p\ge13$, the class of $f$ is one of the seven classes $(\sqrt5^3;0)$, $(2^2\sqrt5^2;0)$, $(2^2\sqrt5^3;0)$, $(2^2\sqrt5^3;2)$, $(2^2\sqrt5^3;3)$, $(2^5\sqrt5^2;9)$, $(2^6\sqrt5^2;282)$.
\item If $p=11$, the class of $f$ is one of these seven or $(2^6\sqrt5^3;296)$, $(2^6\sqrt5^3;316)$.
\item \thinmuskip=3mu minus 1mu If $p=7$, the class of $f$ is one of the seven classes of (1), or $(2^5\sqrt5^2;67)$, $(2^6\sqrt5^2;277)$, $(2^6\sqrt5^2;289)$, $(2^6\sqrt5^3;471)$, or one of the seven classes $(2^4\sqrt5;11)$, $(2^5\sqrt5^2;114)$, $(2^5\sqrt5^3;68)$, $(2^6\sqrt5^2;360)$, $(2^6\sqrt5^2;411)$, $(2^6\sqrt5^3;280)$, $(2^6\sqrt5^3;468)$.
\end{enumerate}
\end{named}

The thirteen classes named in (1)--(3) before the last seven are the classes that the computation identifies as having complex multiplication: by $\mathbb{Q}(\zeta_5)$ for $(\sqrt5^3;0)$, $(2^2\sqrt5^2;0)$, $(2^2\sqrt5^3;0)$, $(2^2\sqrt5^3;2)$, $(2^2\sqrt5^3;3)$, $(2^6\sqrt5^3;296)$, $(2^6\sqrt5^3;316)$, $(2^6\sqrt5^2;289)$, $(2^6\sqrt5^3;471)$, and by $K(i)$ for $(2^5\sqrt5^2;9)$, $(2^6\sqrt5^2;282)$, $(2^5\sqrt5^2;67)$, $(2^6\sqrt5^2;277)$. What we use for $p\ne11$ is only the vanishing of their eigenvalues at the primes inert in the CM field (Lemma 7.2); for the nine classes needed at $p=11$ the complex multiplication is proved in Proposition 7.4. The seven classes of (1) are attached to the trivial solutions: they occur for every $p$.

\begin{proof}
For each class and each prime $p$ allowed by the per-prime test at the $72$ primes of norm at most $400$, the joint conditions of Lemma 6.3 (split $p$) or Lemma 6.4 (inert $p$) were imposed at every prime of norm at most $400$ other than those above $p$, for both choices of $r_1$ (resp. of $\iota$), using exact linear algebra modulo $p$ on the new subspace (Appendix A.5). For split $p\ge11$ every class not listed is eliminated; for inert $p\ge11$ no class other than the seven of (1) passes the per-prime test. At $p=7$ the joint condition of Lemma 6.4 eliminates every class not listed in (3). The computations for split $p$ and for the per-prime test were done with two independent implementations, which agree on all $1{,}828$ classes; the computation for inert $p$ was done with one implementation, from exact Hecke eigenvalues that the second implementation re-verified in its own Brandt module (Appendix A.5).
\end{proof}

\begin{namedrem}{Remark 6.6}[{Controls}]
The seven classes of (1) survive every test at every tested $p$, as they must, since the trivial solutions realise them. The non-primitive solution $32^4+16^5=8^7$ ($t=-1$) gives a newform of level $2^7(\sqrt5)^3$, outside the $28$ levels, as predicted by Remark 4.6(3). Likewise, none of the eleven values of $t$ at which $h(t)$ has good reduction outside $\{2,\sqrt5\}$ and $t$ has the shape of a solution (Remark 10.2) gives a motive at one of the $28$ levels.
\end{namedrem}

\section{The CM classes and the proof of Theorems 3 and 4 for \texorpdfstring{$p\ge13$}{p >= 13}}

\subsection{Vanishing traces}

\begin{named}{Lemma 7.1}[{Vanishing traces}]
Let $(x,y,z)$, $\mathfrak{p}\mid p$, $f$ and $\mathfrak{P}$ be as in Proposition 6.2, and let $\ell\nmid10p$ be a prime.
\begin{enumerate}
\item If $\ell$ is inert in $K$ and $a_{(\ell)}(f)=0$, then $p\mid\ell^2+1$ if $\ell\mid z$, and $p\mid a_{(\ell)}(h_0(t))\in\mathbb{Z}$ if $\ell\nmid z$.
\item If $\ell$ splits, $\ell\mathcal{O}_K=\mathfrak{q}\mathfrak{q}'$, and $a_\mathfrak{q}(f)=a_{\mathfrak{q}'}(f)=0$, then $p\mid\ell+1$ if $\ell\mid z$, and, if $\ell\nmid z$, $p$ divides both $s$ and $v$, where $a_\mathfrak{q}(h_0(t))=(s+v\sqrt5)/2$.
\end{enumerate}
\end{named}

\begin{proof}
(1) If $\ell\mid z$, the trace of $\bar\rho(\mathrm{Frob}_{(\ell)})$ is $\pm(\ell^2+1)$ by Lemma 2.7(4), and it is $0$ modulo $\mathfrak{P}$. If $\ell\nmid z$, $a_{(\ell)}(h_0(t))\equiv a_{(\ell)}(f)=0\pmod{\mathfrak{p}}$ and $a_{(\ell)}(h_0(t))\in\mathbb{Z}$ by Lemma 2.8(2), so $p$ divides it. (2) The case $\ell\mid z$ is as in (1). If $\ell\nmid z$, then $a=a_\mathfrak{q}(h_0(t))$ and $a_{\mathfrak{q}'}(h_0(t))=\sigma(a)$ (Lemma 2.8(3)) both lie in $\mathfrak{p}$, so $a\in\mathfrak{p}\cap\sigma(\mathfrak{p})$, which is $p\mathcal{O}_K$ whether $p$ splits or is inert. As $p$ is odd and prime to $5$, $p\mid(s+v\sqrt5)/2$ in $\mathcal{O}_K$ if and only if $p\mid s$ and $p\mid v$.
\end{proof}

The test of Lemma 7.1 needs only the local data of a solution at one prime $\ell$. Table 4 lists them at the four primes that we use. Twisting by $\chi_5\theta_2$ changes the traces only by a sign, so the table is the same for $J_{x,y}$ and for $h_0(t)$.

\begin{table}[!htb]
\centering
\emph{Table 4. Local data at four auxiliary primes.}\\*[3pt]
\small
\begin{tabular}{@{}lL{0.38\textwidth}L{0.40\textwidth}@{}}
\toprule
$\ell$ & local data of a solution at $\ell$ & primes $p\ge7$, $p\ne\ell$, that pass the test of Lemma 7.1 \\
\midrule
$3$ (inert) & $3\nmid xyz$: $a=2$; $3\mid x$: $a=-4$; $3\mid y$: $a=0$; $3\mid z$: $\ell^2+1=10$ & none, unless $3\mid y$ \\
$11$ (split) & $11\nmid xyz$: $\gcd(s,v)\in\{1,2,3,4\}$; $11\mid y$: $\gcd(s,v)\in\{1,4\}$; $11\mid x$: $a_\mathfrak{q}=a_{\mathfrak{q}'}=0$; $11\mid z$: $\ell+1=12$ & none, unless $11\mid x$ \\
$19$ (split) & $19\nmid xyz$: $\gcd(s,v)\in\{1,2,3,4,8,12\}$; $19\mid xy$: $a_\mathfrak{q}=a_{\mathfrak{q}'}=0$; $19\mid z$: $\ell+1=20$ & none, unless $19\mid xy$ \\
$59$ (split) & $59\nmid xyz$: $\gcd(s,v)\in\{1,2,3,4,5,6,8,9,12,24\}$; $59\mid xy$: $a_\mathfrak{q}=a_{\mathfrak{q}'}=0$; $59\mid z$: $\ell+1=60$ & none, unless $59\mid xy$ \\
\bottomrule
\end{tabular}
\end{table}

The entries for $\ell\nmid xyz$ are over all $t\in\mathbb{F}_\ell\smallsetminus\{0,1\}$, those for $\ell\mid y$ and $\ell\mid x$ over all unit parts. We computed the table by point counting on $C_t$ and on the degenerate fibres over $\mathbb{F}_\ell$ and $\mathbb{F}_{\ell^2}$; it agrees with the trace tables of Appendix A.2, and it can be checked by hand. The entries at $3$, $11$ and $19$, the entries for $59\nmid xyz$, and the resulting last column are also checked in the kernel of Lean 4 (Appendix B).

\subsection{The CM classes}

\begin{named}{Lemma 7.2}[{computed, exact}]
Let $f$ be a newform in one of the classes with complex multiplication by $M$ named in Proposition 6.5. Then $a_\mathfrak{q}(f)=0$ for every prime $\mathfrak{q}\nmid10$ of $K$ of norm at most $400$ that is inert in $M/K$. These are the $38$ primes $(3)$, $(7)$, $(13)$, $(17)$ and the primes above $\ell\equiv4\pmod5$ for $M=\mathbb{Q}(\zeta_5)$, and the $40$ primes above $\ell\equiv\pm1\pmod5$, $\ell\equiv3\pmod4$ for $M=K(i)$. In particular $a_{(3)}(f)=0$ if $M=\mathbb{Q}(\zeta_5)$, and the eigenvalues at both primes above $11$ vanish if $M=K(i)$; the eigenvalues at both primes above $19$ and above $59$ vanish in both cases.
\end{named}

The eigenvalues were computed exactly, as polynomials in a generator of the Hecke field, by one implementation and verified in the Brandt module of the other implementation; the vanishing was checked with exact arithmetic (Appendix A.5), and a Lean 4 proof checks it in the kernel on the exported eigenvalues (Appendix B).

\begin{named}{Proposition 7.3}[{Forced divisors}]
Let $p\ge7$, let $(x,y,z)$ be a primitive solution, and suppose that $\bar\rho_{h_0(t),\mathfrak{p}}\cong\bar\rho_{f,\mathfrak{P}}$ with $f$ in one of the CM classes of Proposition 6.5.
\begin{enumerate}
\item If $M=\mathbb{Q}(\zeta_5)$, then $3\mid y$.
\item If $M=K(i)$ and $p\ne11$, then $11\mid x$.
\item In both cases, $19\mid xy$ if $p\ne19$, and $59\mid xy$ if $p\ne59$.
\end{enumerate}
\end{named}

\begin{proof}
The prime $(3)$ is inert in $\mathbb{Q}(\zeta_5)/K$ because $N(3)=9\not\equiv1\pmod5$; both primes above $11$ are inert in $K(i)/K$ because $11\equiv3\pmod4$; both primes above $19$ and above $59$ are inert in both extensions because $19\equiv59\equiv4\pmod5$ and $19\equiv59\equiv3\pmod4$. Combine Lemma 7.2, Lemma 7.1 and Table 4.
\end{proof}

\begin{named}{Proposition 7.4}[{The CM classes have complex multiplication}]
Let $f$ be a newform in one of the classes $(\sqrt5^3;0)$, $(2^2\sqrt5^2;0)$, $(2^2\sqrt5^3;0)$, $(2^2\sqrt5^3;2)$, $(2^2\sqrt5^3;3)$, $(2^6\sqrt5^3;296)$, $(2^6\sqrt5^3;316)$, and let $M=\mathbb{Q}(\zeta_5)$; or in one of the classes $(2^5\sqrt5^2;9)$, $(2^6\sqrt5^2;282)$, and let $M=K(i)$. Then $f\otimes\chi_{M/K}=f$. Consequently $\rho_{f,\mathfrak{P}}\cong\mathrm{Ind}_M^K\psi$ for a character $\psi$ of $G_M$, and $\bar\rho_{f,\mathfrak{P}}$ is either reducible or has image in the normaliser of a Cartan subgroup, with $\bar\rho_{f,\mathfrak{P}}(G_M)$ in the Cartan subgroup.
\end{named}

\begin{proof}
The character $\chi=\chi_{M/K}$ has conductor $(\sqrt5)$ for $M=\mathbb{Q}(\zeta_5)$ and conductor $(2)^2$ at $2$ (and none elsewhere) for $M=K(i)$. For an automorphic representation $\pi$ of $\mathrm{GL}_2$ over a local field and a character $\chi$, the conductor exponent of $\pi\otimes\chi$ is at most $\max(a(\pi),2a(\chi))$. Hence $g=f\otimes\chi$ is a newform of level dividing $2^6(\sqrt5)^3$, so $g$ lies in one of the classes of Table 3. By Lemma 7.2, $a_\mathfrak{q}(g)=\chi(\mathfrak{q})a_\mathfrak{q}(f)=a_\mathfrak{q}(f)$ at all $72$ primes of norm at most $400$. For the seven classes with $M=\mathbb{Q}(\zeta_5)$, the tuple of exact minimal polynomials of $a_\mathfrak{q}(f)$ at the eight primes of Section 6.2 occurs for no other class among the $1{,}828$; so $g$ is a Galois conjugate of $f$. The classes $(2^5\sqrt5^2;9)$ and $(2^6\sqrt5^2;282)$ share their eight minimal polynomials, but their eigenvalues at the two primes above $41$ are nonzero and of opposite sign, for the embeddings that agree at a prime above $29$ (computed); so again $g$ is a Galois conjugate of $f$. Finally let $\mathfrak{q}_0$ be the prime of Table 5. It splits in $M$, and $a_{\mathfrak{q}_0}(f)$ generates the Hecke field of the class, which is quadratic. Then $a_{\mathfrak{q}_0}(g)=\chi(\mathfrak{q}_0)a_{\mathfrak{q}_0}(f)=a_{\mathfrak{q}_0}(f)$, while the other conjugate of $f$ has the other root of the minimal polynomial as its eigenvalue at $\mathfrak{q}_0$. Hence $g=f$. The last statement is the standard description of the Galois representations of CM forms.
\end{proof}

\begin{table}[!htb]
\centering
\emph{Table 5. The primes $\mathfrak{q}_0$ in the proof of Proposition 7.4 and the minimal polynomials of $a_{\mathfrak{q}_0}(f)$ (computed, exact).}\\*[3pt]
\small
\begin{tabular}{@{}llll@{}}
\toprule
class & $M$ & $\mathfrak{q}_0$ & minimal polynomial \\
\midrule
$(\sqrt5^3;0)$ & $\mathbb{Q}(\zeta_5)$ & $(7-2\varphi)$, norm $31$ & $T^2+11T-1$ \\
$(2^2\sqrt5^2;0)$ & $\mathbb{Q}(\zeta_5)$ & $(4-\varphi)$, norm $11$ & $T^2-4T-16$ \\
$(2^2\sqrt5^3;0)$ & $\mathbb{Q}(\zeta_5)$ & $(4-\varphi)$, norm $11$ & $T^2+T-1$ \\
$(2^2\sqrt5^3;2)$ & $\mathbb{Q}(\zeta_5)$ & $(4-\varphi)$, norm $11$ & $T^2-9T+19$ \\
$(2^2\sqrt5^3;3)$ & $\mathbb{Q}(\zeta_5)$ & $(4-\varphi)$, norm $11$ & $T^2+11T+29$ \\
$(2^6\sqrt5^3;296)$ & $\mathbb{Q}(\zeta_5)$ & $(4-\varphi)$, norm $11$ & $T^2-11T+29$ \\
$(2^6\sqrt5^3;316)$ & $\mathbb{Q}(\zeta_5)$ & $(7-2\varphi)$, norm $31$ & $T^2+11T-1$ \\
$(2^5\sqrt5^2;9)$ & $K(i)$ & $(6-\varphi)$, norm $29$ & $T^2-80$ \\
$(2^6\sqrt5^2;282)$ & $K(i)$ & $(6-\varphi)$, norm $29$ & $T^2-80$ \\
\bottomrule
\end{tabular}
\end{table}

\subsection{Proof of Theorems 3 and 4 for \texorpdfstring{$p\ge13$}{p >= 13}}

\emph{Proof of Theorem 3 for $p\ge13$.} Let $(x,y,z)$ be a primitive solution with $3\nmid yz$ and $11\nmid x$, and let $\mathfrak{p}\mid p$. By Proposition 5.3, $\bar\rho_{h_0(t),\mathfrak{p}}$ is irreducible, so Proposition 6.2 gives a newform $f$ with $\bar\rho_{h_0(t),\mathfrak{p}}\cong\bar\rho_{f,\mathfrak{P}}$, and by Proposition 6.5(1) $f$ lies in one of seven CM classes. If its CM field is $\mathbb{Q}(\zeta_5)$, Proposition 7.3(1) gives $3\mid y$; if it is $K(i)$, Proposition 7.3(2) gives $11\mid x$. Both contradict the hypotheses.

\emph{Proof of Theorem 4 for $p\ge13$.} Assume $3\nmid z$, and $19\nmid xy$ if $p\ne19$, $59\nmid xy$ if $p=19$. As above, $f$ lies in one of the seven CM classes, and Proposition 7.3(3) gives $19\mid xy$ if $p\ne19$ and $59\mid xy$ if $p=19$.

For $p=11$, Theorems 3 and 4 follow from Theorem 2 (Section 8).

\section{The exponent \texorpdfstring{$11$}{11}}

Let $\mathfrak{p}_4=(11,\varphi-4)=(1-3\varphi)$ and $\mathfrak{p}_8=(11,\varphi-8)=(2-3\varphi)$ be the two primes of $K$ above $11$; they are exchanged by $\sigma$. In this section no coprimality or side condition is assumed unless stated.

\subsection{The Borel case}

For $\mathfrak{p}\mid11$, the $\mathfrak{p}$-torsion of the family $J_t$ is a local system of $\mathbb{F}_{11}$-vector spaces of rank $2$ on $U_K$. The $\mathbb{P}^1(\mathbb{F}_{11})$-bundle of its lines defines a cover $Y_B(\mathfrak{p})\to\mathbb{P}^1_t$ of degree $12$, defined over $K$; for $t\in U(K)$, the $K$-points of $Y_B(\mathfrak{p})$ above $t$ are the $G_K$-stable lines of $J_t[\mathfrak{p}]$. The geometric monodromy group is $\mathrm{PSL}_2(\mathbb{F}_{11})$, with local monodromies of orders $2$, $5$ and $11$ at $t=\infty$, $0$ and $1$. The class-algebra constant of the triple of conjugacy classes of these orders in $\mathrm{PSL}_2(\mathbb{F}_{11})$ equals the order of the group, so there is exactly one such cover for each of the two classes of elements of order $5$; the covers for $\mathfrak{p}_4$ and $\mathfrak{p}_8$ are Galois conjugate. By the Riemann--Hurwitz formula, $Y_B(\mathfrak{p})$ has genus $1$.

\begin{named}{Proposition 8.1}
For every $t\in\mathbb{Q}\smallsetminus\{0,1\}$ and both primes $\mathfrak{p}\mid11$, the $G_K$-module $J_t[\mathfrak{p}]$ is irreducible. In particular, for every solution of $x^4+y^5=z^{11}$ with $xyz\ne0$, primitive or not, $\bar\rho_{h_0(t),\mathfrak{p}}$ is irreducible.
\end{named}

\begin{proof}
(1) \emph{A model.} The curve $Y_B(\mathfrak{p}_8)$ is isomorphic over $K$ to the elliptic curve
\begin{equation*}
E:\ y^2+y=x^3+(\varphi-1)x^2+(\varphi+1)x+1-\varphi,
\end{equation*}
with label 2.2.5.1-1331.1-f1 in \cite{LMFDB}, of conductor $\mathfrak{p}_4\mathfrak{p}_8^2$, and the function $s=t/(t-1)$ on it is
\begin{equation*}
s=\frac{P_6(x)+Q_5(x)\,y}{x-29\varphi-20},
\end{equation*}
where $8000P_6=(836x^6-1137x^5-1736x^4+55853x^3+100380x^2+61795x-17124)\varphi+(-1353x^6+1791x^5+5778x^4+22581x^3+67410x^2+45230x-15048)$ and $8000Q_5=(322x^5+741x^4-3552x^3-12013x^2-101136x-21933)\varphi+(-521x^5-1193x^4+5771x^3-7421x^2-71217x-8386)$. The function $s$ has a pole of order $11$ at the origin $O$ and a simple pole at $S_2=(29\varphi+20,\,247\varphi+150)$, both above $t=1$. This model was obtained in two ways: by pulling back the Hilbert modular polynomial of level $11$ of Milio and Robert \cite{MR20} to the family, and by a direct computation of the Belyi map (search over finite fields, $\ell$-adic lifting, exact reconstruction over $K$); the two agree. It was checked against the Frobenius data of the family on $12{,}204$ fibres at $66$ primes. The model for $\mathfrak{p}_4$ is the Galois conjugate.

(2) \emph{The Mordell--Weil group.} $E(K)$ is free of rank $1$, generated by $G=(3+3\varphi,\,5+11\varphi)$, and $S_2=8G$. A $2$-descent over $K$ with class groups certified unconditionally gives $2$-Selmer rank $1$; since the torsion of $E(K)$ is trivial and $G$ has infinite order, the rank is $1$, and $G$ generates $E(K)$ (saturation with explicit height bounds). As a cross-check, the root number of $E/K$ is $-1$ and $L'(E/K,1)=1.5742695010919\ldots$, computed with PARI/GP 2.19.1 at $57$ decimal digits, where the check of the functional equation gives an error below $2^{-200}$. The curve is modular \cite{FLS15} and has multiplicative reduction at $\mathfrak{p}_4$, so the Gross--Zagier formula of Zhang \cite{Zha01} and the Euler system argument of Nekov\'a\v{r} \cite{Nek07} give rank $1$ independently.

(3) \emph{Chabauty.} Since the rank $1$ is less than $[K:\mathbb{Q}]=2$, elliptic Chabauty applies. A Mordell--Weil sieve with the primes $29$ and $41$ shows that every $Q=nG$ with $t(Q)\in\mathbb{Q}\cup\{\infty\}$ has $n\equiv0$ or $8\pmod{144}$; this finite computation is also checked in the kernel of Lean 4, given the rank, the generator and the reductions of $E$ and of $s$ (Appendix B). In the class of $S_2$ the $29$-adic Strassmann bound is $1$, and in the class of $O$ the only zero is $k=0$, of multiplicity $11$; so $\{Q\in E(K):t(Q)\in\mathbb{Q}\cup\{\infty\}\}=\{O,S_2\}$, both above $t=1$. A second computation with other sieve primes ($59$, $109$, $149$, $199$) and the Chabauty prime $59$ gives the same two points.

Hence no $t\in\mathbb{Q}\smallsetminus\{0,1\}$ has a $K$-point of $Y_B(\mathfrak{p}_8)$ above it, and by conjugation the same holds for $\mathfrak{p}_4$.
\end{proof}

\subsection{The two Cartan cases}

\begin{named}{Lemma 8.2}
Let $(x,y,z)$ be a primitive solution with $p=11$, $\mathfrak{p}\mid11$, and suppose $\bar\rho=\bar\rho_{h_0(t),\mathfrak{p}}\cong\bar\rho_{f,\mathfrak{P}}$, where $f$ has complex multiplication by $M$ (Proposition 7.4) and $\bar\rho$ is irreducible.
\begin{enumerate}
\item If $M=\mathbb{Q}(\zeta_5)$, then $\bar\rho(G_M)$ is contained in a split Cartan subgroup; in particular $\bar\rho|_{G_{\mathbb{Q}(\zeta_5)}}$ is reducible.
\item If $M=K(i)$, then $\bar\rho(G_M)$ is contained in a non-split Cartan subgroup $C$, and $\bar\rho(G_K)$ in its normaliser.
\end{enumerate}
\end{named}

\begin{proof}
By Proposition 7.4, $\bar\rho\cong\mathrm{Ind}_M^K\bar\psi$, so $\bar\rho(G_M)$ lies in a Cartan subgroup $C$ and $\bar\rho(G_K)$ in its normaliser. (1) Here $\mathfrak{p}$ splits in $M$ because $11\equiv1\pmod5$, so $I_\mathfrak{p}\subset G_M$, and by Raynaud's theorem $\bar\psi|_{I_\mathfrak{p}}=\omega^a$ for some $a$, with values in $\mathbb{F}_{11}^\times$. If $C$ were non-split, the two characters of $G_M$ on $\bar\rho$ would be $\bar\psi$ and $\bar\psi^{11}$, so $\det\bar\rho|_{I_\mathfrak{p}}=\omega^{2a}$; but the determinant is the cyclotomic character, so $2a\equiv1\pmod{10}$, which is impossible. (2) Here $\mathfrak{p}$ is inert in $M$ because $11\equiv3\pmod4$, and $M/K$ is unramified at $\mathfrak{p}$, so again $I_\mathfrak{p}\subset G_M$, while a Frobenius element at $\mathfrak{p}$ lies outside $G_M$ and acts on the tame inertia by $g\mapsto g^{11}$. Hence the two characters of $\bar\rho|_{I_\mathfrak{p}}$ are $\bar\psi|_{I_\mathfrak{p}}$ and $\bar\psi|_{I_\mathfrak{p}}^{11}$, with product $\omega$. Writing $\bar\psi|_{I_\mathfrak{p}}=\omega_2^b$ with $\omega_2$ a fundamental character of level $2$, we get $12b\equiv12\pmod{120}$, so $b$ is odd; but $C$ split would need $\bar\psi|_{I_\mathfrak{p}}$ to take values in $\mathbb{F}_{11}^\times$, that is $12\mid b$. So $C$ is non-split.
\end{proof}

\subsection{The case \texorpdfstring{$M=\mathbb{Q}(\zeta_5)$}{M = Q(zeta5)}}

\begin{named}{Proposition 8.3}
Let $\mathfrak{p}\mid11$. The points $Q\in E(\mathbb{Q}(\zeta_5))$ with $t(Q)\in\mathbb{Q}\cup\{\infty\}$ are $O$ and $S_2$, above $t=1$, and two points $T_0,T_1$ above $t=0$, exchanged by $\mathrm{Gal}(\mathbb{Q}(\zeta_5)/K)$. Consequently there is no $t\in\mathbb{Q}\smallsetminus\{0,1\}$ for which $J_t[\mathfrak{p}]$ has a $G_{\mathbb{Q}(\zeta_5)}$-stable line.
\end{named}

\begin{proof}
Write $\mathbb{Q}(\zeta_5)=K(\sqrt d)$ with $d=-\varphi-2$. Then $\mathrm{rank}\,E(\mathbb{Q}(\zeta_5))=\mathrm{rank}\,E(K)+\mathrm{rank}\,E^{(d)}(K)$. $2$-descents over $K$ with class groups certified unconditionally give $2$-Selmer rank $1$ for both $E$ and $E^{(d)}$, whose $2$-torsion over $K$ is trivial; so $E(\mathbb{Q}(\zeta_5))$ has rank at most $2$, and the independent points $G$ and $g_2=(\zeta_5^2,\,\zeta_5^3-\zeta_5)$ show that it has rank $2$. It is generated by $G$ and $g_2$, with trivial torsion (saturation with explicit height bounds). As a cross-check, the twist $E^{(d)}$ has conductor of norm $33275$, root number $-1$ and $L'(E^{(d)}/K,1)=4.4588669761564\ldots$ (PARI/GP 2.19.1, $57$ decimal digits, functional-equation error below $2^{-200}$), and it is modular \cite{FLS15} with a prime of multiplicative reduction, so \cite{Zha01,Nek07} give rank $1$ for it independently. As $2<[\mathbb{Q}(\zeta_5):\mathbb{Q}]=4$, elliptic Chabauty applies. Three computations determine the set in the statement.

\begin{enumerate}
\item A Mordell--Weil sieve and elliptic Chabauty at $41$, and independently at $101$ (both split completely in $\mathbb{Q}(\zeta_5)$). The residue classes that survive are those of the four known points and classes of points of $E(K)$; in the latter, $s(Q)\in K$ forces $Q\in E(K)$, and Proposition 8.1, step (3), applies. The sieve at $41$ (index $6{,}912$, eight surviving classes) is also checked in the kernel of Lean 4, given the generators and the reductions (Appendix B).
\item A separate program (PARI/GP) with the sieve primes $29$, $41$, $241$ modulo $144$ and $41$-adic elliptic Chabauty, after a $2$-descent of its own.
\item A third program with a different parametrisation of the $41$-adic analytic step (the locus $s(z_1)=\dots=s(z_4)$ over the four embeddings), which reproduces the sieve (index $6{,}912$, eight surviving classes) and the zeros.
\end{enumerate}

All three give the four points. A $G_{\mathbb{Q}(\zeta_5)}$-stable line of $J_t[\mathfrak{p}]$ gives a point of $Y_B(\mathfrak{p})\cong E$ over $\mathbb{Q}(\zeta_5)$ above $t$.
\end{proof}

\subsection{The case \texorpdfstring{$M=K(i)$}{M = K(i)}}

\begin{named}{Proposition 8.4}
No primitive solution of $x^4+y^5=z^{11}$ has $\bar\rho_{h_0(t),\mathfrak{p}}$ as in Lemma 8.2(2).
\end{named}

\begin{proof}
(1) \emph{A forced divisor.} The prime $31$ splits in $K$ and $31\equiv3\pmod4$, so both primes above $31$ are inert in $K(i)/K$ and their Frobenius elements lie in $N\smallsetminus C$, where they have trace $0$. The argument of Lemma 7.1(2) with the local data at $31$ (for $31\nmid xyz$, $\gcd(s,v)\in\{1,2,3,4,5,6,8,12\}$; for $31\mid y$, no $p\ge7$ passes; for $31\mid z$, $p\mid32$) shows $31\mid x$. The finite part of this step is also checked in the kernel of Lean 4 (Appendix B).

(2) \emph{Discs.} Then $u=1/(t-1)=-x^4/z^{11}$ has $v_{31}(u)\ge4$, so the point of the non-split Cartan cover $Y_{\mathrm{ns}}(\mathfrak{p})\to\mathbb{P}^1_t$ defined by $\bar\rho$ reduces, at both primes of $K$ above $31$, into the residue discs above $t=\infty$. The cover $Y_{\mathrm{ns}}(\mathfrak{p})$ has degree $55$ and genus $5$; its Jacobian has no quotient of rank $0$ over $K$. For one of the two primes $\mathfrak{p}\mid11$ it is the curve $Z$ of \cite[Section~18]{Tiw26b}, as a comparison of Frobenius polynomials shows; Tiwari proves that every nonzero divisor of degree $0$ supported on its five points above $t=1$ has infinite order in the Jacobian \cite[Thm.~18.1]{Tiw26b}.

(3) \emph{A correspondence.} In $\mathrm{PSL}_2(\mathbb{F}_{11})$, the points of $Y_{\mathrm{ns}}(\mathfrak{p})$ above $t$ correspond to the $55$ involutions, and those of the cover $Y_{A_5}$ attached to a conjugacy class of subgroups isomorphic to $A_5$ to the $11$ subgroups of the class. The incidence relation ``the involution lies in the subgroup'' defines a correspondence of degree $165$, defined over $L=\mathbb{Q}(\sqrt5,\sqrt{-11})$, and hence a map $\phi:Y_{\mathrm{ns}}(\mathfrak{p})(K)\to E_L(L)$, $P\mapsto[T(P)]-[T(Q_\infty)]$, where $E_L$ is the Jacobian of the genus-one curve $Y_{A_5}$ over $L$, $T(P)$ is the sum of the three incident points, and $Q_\infty$ is the point above $t=\infty$ given by the trivial solution $x=0$. An explicit model of $Y_{A_5}$ was checked against the family on $910$ fibres.

(4) \emph{Chabauty.} The group $E_L(L)$ has rank $2<[L:\mathbb{Q}]=4$. Indeed, a $2$-descent over $L$ gives $2$-Selmer rank $2$; the class groups and units that it uses, those of $L$ and of the field of degree $12$ generated by $E_L[2]$ (both of class number $2$), are certified unconditionally. The torsion of $E_L(L)$ is trivial, and two independent points $P_1,P_2$ (regulator $0.3231\ldots$) give the lower bound. This uses neither the modularity of $E_L$ nor an analytic rank. The prime $31$ splits completely in $L$. The local monodromy at $t=\infty$ and the Frobenius elements at the primes above $31$ (reflections in $N\smallsetminus C$ commuting with the monodromy) leave seven possible configurations of the residue discs at each of the two primes above $31$, hence $49$ pairs. For each pair, the $31$-adic logarithm of $\phi(P)$ is an explicit power series in a local parameter, and the two annihilators of $\log E_L(L)$ give two equations. In $40$ pairs the constant term has strictly smaller valuation than all other terms, so there is no zero; $8$ pairs are impossible by the square classes of the local parameters; in the remaining pair the only zero is $u=0$, the point $Q_\infty$, with Strassmann bound $1$. All decisive valuations are at most $4$, far inside the precision used ($31^{45}$).

Hence the point is $Q_\infty$, that is $x=0$, which is not a primitive solution.
\end{proof}

This computation has one implementation (Appendix A.8). For $p=11$ the variants of Remark 8.6 avoid it.

\subsection{Proof of Theorem 2}

\emph{Proof of Theorem 2.} Let $(x,y,z)$ be a primitive solution of $x^4+y^5=z^{11}$ and $\mathfrak{p}\mid11$. By Proposition 8.1, $\bar\rho=\bar\rho_{h_0(t),\mathfrak{p}}$ is irreducible, so by Proposition 6.2 there is a newform $f$ with $\bar\rho\cong\bar\rho_{f,\mathfrak{P}}$, and by Proposition 6.5(2) its class is one of the nine classes listed there. By Proposition 7.4, $f$ has complex multiplication by $\mathbb{Q}(\zeta_5)$ or by $K(i)$. In the first case, Lemma 8.2(1) shows that $J_t[\mathfrak{p}]$ (a twist of $\bar\rho$ by a character) has a $G_{\mathbb{Q}(\zeta_5)}$-stable line, which contradicts Proposition 8.3 because $t\notin\{0,1\}$. In the second case Proposition 8.4 gives a contradiction.

\begin{namedrem}{Remark 8.5}
Proposition 8.1 holds without coprimality: it also covers the non-primitive solutions $(2^{30})^4+(2^{24})^5=(2^{11})^{11}$ with $t=-1$. The rational CM point $t_0=243/242$ of the family, with complex multiplication by $K(\sqrt{-(5+\sqrt5)})$, does not lift to $Y_B(\mathfrak{p})$ either.
\end{namedrem}

\begin{namedrem}{Remark 8.6}[{Variants at $p=11$}]
Propositions 8.1, 6.5(2), 7.3(3) and Lemma 7.2 show that $x^4+y^5=z^{11}$ has no primitive solution with $19\nmid xy$, or with $59\nmid xy$, without using Propositions 8.3 and 8.4. In the same way $3\nmid y$ excludes the classes with complex multiplication by $\mathbb{Q}(\zeta_5)$, and $31\nmid x$ (or $191\nmid x$) excludes those with complex multiplication by $K(i)$, by step (1) of the proof of Proposition 8.4.
\end{namedrem}

\section{The exponent \texorpdfstring{$7$}{7}}

In this section $p=7$. The prime $7$ is inert in $K$, so $\mathfrak{p}=(7)$ and $\mathcal{O}_K/\mathfrak{p}=\mathbb{F}_{49}$. We prove Theorem 5: the argument of Section 7 goes through, except that seven classes without complex multiplication survive the elimination (Proposition 6.5(3)). Four of them are excluded below by local arguments at $2$ that use no side condition. The other three have conductor exponent $2$ at $\sqrt5$; they are excluded by their root numbers at $\sqrt5$, once the local types of the solutions at $\sqrt5$ are known (Section 9.4).

\subsection{Local types of solutions at \texorpdfstring{$2$}{2}}

\begin{named}{Lemma 9.1}[{Inertia at $2$}]
Let $(x,y,z)$ be a primitive solution, $p\ge7$, $\mathfrak{p}\mid p$, and $\bar\rho=\bar\rho_{h_0(t),\mathfrak{p}}$.
\begin{enumerate}
\item In the classes $X_1$ and $X_3$, $\bar\rho(I_2)$ is isomorphic to the quaternion group $Q_8$, and its image in $\mathrm{PGL}_2$ is $V_4$.
\item In the class $Z$, $\bar\rho|_{P}$ is the scalar character $\eta|_P$, where $P$ is the wild inertia group and $\eta=\chi_{-2}$; the semisimplification of $\bar\rho|_{I_2}$ is $\eta\xi\oplus\eta\xi^{-1}$ with $\xi$ a character of the tame inertia group of order dividing $3$ or $5$; and the image of $I_2$ in $\mathrm{PGL}_2$ is cyclic of order dividing $15p$.
\end{enumerate}
\end{named}

\begin{proof}
(1) In the classes $X_1$, $X_3$ the model (2.1) has $v_2(\Delta)=12$ and integral $j$, so $E_t$ has potentially good reduction at $2$, and the image $\Phi$ of the inertia group on $E_t[3]$ lies in the kernel $Q_8$ of $\mathrm{SL}_2(\mathbb{F}_3)\to C_3$, because $\Delta$ is a unit times a cube. Write $E_{x,y}\cong G_{s,y}:Y^2=X^3+4s^2X^2-4yX$ with $s=x/y\in2\mathbb{Z}_2$. The field $\mathbb{Q}_2(G_{s,y}[3])$ depends only on $y\bmod64$ and on whether $v_2(s)=1$ or $v_2(s)\ge2$: the quartic $h(Z)=3Z^4+8s^2Z^3-6yZ^2-y^2$ (with $\psi_3(2Z)=16h(Z)$) has only unit roots, with $v_2(Z^2-y)=1$, $v_2(h'(Z))=3$ and pairwise differences of valuation $1$, and moving $(s,y)$ within a cell changes $h$ by terms of valuation at least $7>2\cdot3$, so Newton's lemma matches the roots; the $Y$-coordinates follow because $Y^2=8Z(Z^2+2s^2Z-y)$ changes by a square factor. On each of the $64$ cells the roots of $\psi_3$ generate a totally ramified quartic extension of $\mathbb{Q}_2$ (computed with PARI/GP), so the inertia group acts transitively on the four lines of $E_t[3]$, and $\Phi=Q_8$. As $|\Phi|$ is prime to $5$, Proposition 2.4 and Brauer theory show that the image of $I_2$ under $\rho_{h_0(t),\lambda}$ is an extension of $\Phi$ by a pro-$5$ group; it is finite, because $t$ lies near $\infty$, where the local monodromy of the family has finite order, so it is $\Phi\times C_{5^k}$, and $k=0$ because the determinant is trivial on inertia. The image of inertia of an abelian variety with potentially good reduction does not depend on $\lambda'\nmid2$, and reduction modulo $\mathfrak{p}$ is faithful on a group of order prime to $p$.

(2) The first assertion is in the proof of Proposition 4.2: $E_t$ is the twist by $\eta$ of a Tate curve, whose representation is trivial on $P$. Then $\tau=\bar\rho\otimes\eta^{-1}$ is trivial on $P$, so $\tau|_{I_2}$ factors through the tame inertia group. Let $g$ be the image of a topological generator, with eigenvalues $\xi,\xi'$; then $\xi\xi'=1$, since the determinant is trivial on $I_2$ and $\eta^2=1$. A Frobenius element conjugates $g$ to $g^4$, so $\{\xi^4,\xi'^4\}=\{\xi,\xi'\}$, whence $\xi^3=1$ or $\xi^5=1$. The image of $g$ in $\mathrm{PGL}_2$ is the product of a semisimple element with eigenvalue ratio $\xi^2$ and a commuting unipotent element of order $1$ or $p$.
\end{proof}

\subsection{Four classes excluded at \texorpdfstring{$2$}{2}}

\begin{named}{Lemma 9.2}[{Exponent}]
For $p\ge7$, no class at a level $2^4(\sqrt5)^b$ is the class of a solution. This excludes $(2^4\sqrt5;11)$.
\end{named}

\begin{proof}
By Corollary 4.5 the exponent at $2$ of the level is never $4$.
\end{proof}

\begin{named}{Proposition 9.3}[{A root-number test at $2$}]
Let $p\ge7$, and let $f$ be a newform of level $2^5(\sqrt5)^b$ with $\bar\rho_{h_0(t),\mathfrak{p}}\cong\bar\rho_{f,\mathfrak{P}}$ for a primitive solution. Let $\psi_\varphi=\chi_\varphi$ be the character of $K(\sqrt\varphi)/K$, which is unramified at $\sqrt5$ and has conductor exponent $2$ at $2$. Then $\varepsilon(\tfrac12,\pi_2(f)\otimes\psi_\varphi)=-\varepsilon(\tfrac12,\pi_2(f))$, where $\pi_2(f)$ is the local component of $f$ at $2$.
\end{named}

\begin{proof}
By Corollary 4.5 the solution lies in class $X_3$, the only class of exponent $5$. The local representations $\pi_2(f)$ and $\pi_2(h_0(t))$ both have odd conductor exponent $5$ and determinant trivial on inertia, so both are supercuspidal and irreducible on $I_2$. Their restrictions to $I_2$ factor through finite groups of order prime to $p$ with isomorphic reductions, hence are isomorphic; so the two representations of the Weil group differ by an unramified character $\mu$ with $\mu^2=1$, and $\mu$ is trivial because $\bar\rho|_{I_2}$ is irreducible. So $\pi_2(f)\cong\pi_2(h_0(t))$, and by the proof of Lemma 9.1(1), $\pi_2(h_0(t))$ is the base change to $\mathbb{Q}_4$ of the local representation of $E_t$ at $2$. Hence the ratio of root numbers is the ratio of the local root numbers at $(2)$ of $E_t\otimes\psi_\varphi$ and $E_t$ over $K$. These depend only on $\mathbb{Q}_2(E_t[3])$, hence only on the cell (proof of Lemma 9.1), and the ratio is $-1$ on all $32$ cells of $X_3$ (computed in three ways: global root numbers over $K$ corrected by the odd places, the same over $\mathbb{Q}$ for the twists defined over $\mathbb{Q}$, and the functional equation).
\end{proof}

\begin{named}{Corollary 9.4}
The class $(2^5\sqrt5^3;68)$ is not the class of a solution, for any $p\ge7$.
\end{named}

\begin{proof}
Let $f$ be in this class and $g=f\otimes\psi_\varphi$. As $2a(\psi_\varphi)=4<5$, $g$ has level $2^5(\sqrt5)^3$. The exact minimal polynomials of the eigenvalues of $g$ at the eight primes of Section 6.2 are those of the class $(2^5\sqrt5^3;22)$, and no other class at this level has them (computed); so $g$ lies in $(2^5\sqrt5^3;22)$. Both classes have Atkin--Lehner eigenvalue $W_2=-1$, in two independent implementations. Since $B$ is unramified at all finite places, the Atkin--Lehner eigenvalue at $2$ of a newform with trivial character is the local root number $\varepsilon(\tfrac12,\pi_2)$. So the ratio of Proposition 9.3 is $+1$ for $f$.
\end{proof}

As a control, the class $(2^5\sqrt5^2;9)$ of the trivial solution $(0,-1,-1)$, a limit of class $X_3$, and its twist $(2^5\sqrt5^2;67)$ by $\psi_\varphi$ have $W_2=-1$ and $W_2=+1$: their ratio is $-1$, as Proposition 9.3 predicts for a genuine object.

\begin{named}{Lemma 9.5}[{Conductor exponent $3$ at $2$}]
Let $F/\mathbb{Q}_2$ be a finite extension and $\tau$ an irreducible two-dimensional representation of the Weil group of $F$ with $\det\tau|_{I_F}=1$ and conductor exponent $3$. Then the image of $I_F$ in $\mathrm{PGL}_2$ is $C_2$ or contains $A_4$.
\end{named}

\begin{proof}
If $\tau=\mathrm{Ind}_E^F\theta$ with $E/F$ quadratic: for $E/F$ unramified the exponent $2a(\theta)$ is even; for $E/F$ ramified the exponent is $a(\theta)+d(E/F)$ with $d(E/F)\in\{2,3\}$, and $d=3$ forces $a(\theta)=0$, so $\theta^c=\theta$ and $\tau$ is reducible. So $d=2$ and $a(\theta)=1$; then $\theta|_{\mathcal{O}_E^\times}$ factors through $k_E^\times=k_F^\times$, on which the conjugation acts trivially, so $\tau|_{I_E}$ is scalar, and the projective image of $I_F$ is generated by the image of $I_F/I_E\cong C_2$. If $\tau$ is primitive, the projective image of $I_F$ is a normal subgroup with cyclic quotient of $A_4$ or $S_4$: $A_4$, $S_4$ or $V_4$. In the last case $\tau(I_F)\subset\mathrm{SL}_2$ is the preimage $Q_8$, a $2$-group, so the ramification groups satisfy $G_0=G_1$ and the Swan conductor is at least $2$, giving exponent at least $4$.
\end{proof}

\begin{named}{Proposition 9.6}
The classes $(2^6\sqrt5^3;468)$ and $(2^6\sqrt5^3;280)$ are not the classes of solutions at $p=7$.
\end{named}

\begin{proof}
A solution matching a class at a level with $2$-exponent $6$ lies in class $X_1$ or $Z$ (Corollary 4.5).

\begin{enumerate}
\item The class $(2^6\sqrt5^3;468)$ is the twist of $(2^3\sqrt5^3;2)$ by $\chi_{-2}$: the twisted minimal polynomials at the eight primes are those of $(2^3\sqrt5^3;2)$ and of no other class (computed). A newform of level $2^3(\sqrt5)^3$ has odd conductor exponent $3$ at $2$ and trivial character, so its local component at $2$ is supercuspidal (principal series and twists of the Steinberg representation with trivial central character have even exponent or exponent $1$), and by Lemma 9.5 its projective inertia image is $C_2$ or contains $A_4$. Twisting does not change the projective image, and reduction modulo $\mathfrak{P}$ is faithful on these groups, whose orders are prime to $7$. By Lemma 9.1, a solution in class $X_1$ has projective inertia image $V_4$, and one in class $Z$ a cyclic group of order dividing $105$. Neither matches.
\item The class $(2^6\sqrt5^3;280)$ is the twist of $(2\sqrt5^3;0)$ by $\chi_{-(5+\sqrt5)}$ (computed in the same way). A newform of level $2(\sqrt5)^3$ is an unramified twist of the Steinberg representation at $2$. Its monodromy does not vanish modulo any prime above $7$: otherwise, by Mazur's principle at $(2)$ \cite{Jar04} (note $N(2)=4\not\equiv1\pmod7$), $(2\sqrt5^3;0)$ would be congruent modulo a prime above $7$ to a newform of level $(\sqrt5)^3$, and there is only the class $(\sqrt5^3;0)$; but the greatest common divisor of the resultants of the minimal polynomials of the two classes at the eight primes is $25$ (computed). So $\bar\rho_f(I_2)$ contains an element of order $7$, and the semisimplification of $\bar\rho_f|_{I_2}$ is $\chi\oplus\chi$ with $\chi=\chi_{-(5+\sqrt5)}|_{I_2}$. In class $X_1$, $\bar\rho(I_2)\cong Q_8$ has no element of order $7$. In class $Z$ the semisimplification is $\eta\xi\oplus\eta\xi^{-1}$; a match would force $\xi=\chi\eta^{-1}=\chi_{2(5+\sqrt5)}|_{I_2}=\chi_{\varphi\sqrt5}|_{I_2}$, the restriction to inertia of the character of $\mathbb{Q}(\zeta_{20})^+/K$, which has order $2$ because $\mathbb{Q}(\zeta_{20})^+$ is ramified at $2$ and $K$ is not; but $\xi$ has odd order. \qedhere
\end{enumerate}
\end{proof}

\subsection{Reduction to three classes}

\begin{named}{Proposition 9.7}
Let $(x,y,z)$ be a primitive solution of $x^4+y^5=z^7$ with $3\nmid z$, and with either $3\nmid y$ and $11\nmid x$, or $19\nmid xy$. Then $\sigma(t)=0$, $x$ or $z$ is even, and $\bar\rho_{h_0(t),(7)}\cong\bar\rho_{f,\mathfrak{P}}$ for a newform $f$ in one of the three classes $(2^5\sqrt5^2;114)$, $(2^6\sqrt5^2;411)$, $(2^6\sqrt5^2;360)$. If $19\nmid xy$, the class of $f$ is $(2^6\sqrt5^2;360)$.
\end{named}

\begin{proof}
By Proposition 5.3, $\bar\rho=\bar\rho_{h_0(t),(7)}$ is irreducible, and Proposition 6.2 gives $f$ with $\bar\rho\cong\bar\rho_{f,\mathfrak{P}}$; by Proposition 6.5(3) its class is in the list there. If $f$ is in one of the eleven classes with vanishing eigenvalues at the primes inert in $\mathbb{Q}(\zeta_5)$ or in $K(i)$, Proposition 7.3 (with $p=7\ne11,19$) gives $3\mid y$ or $11\mid x$, and $19\mid xy$: a contradiction. Of the seven remaining classes, four are excluded by Lemma 9.2, Corollary 9.4 and Proposition 9.6. The other three have $\sqrt5$-exponent $2$, so $\sigma(t)=0$ (Proposition 4.4), and $2$-exponent $5$ or $6$, so $x$ or $z$ is even (Lemma 4.1). Finally, a newform in the class $(2^5\sqrt5^2;114)$ or $(2^6\sqrt5^2;411)$ has $a_\mathfrak{q}(f)=0$ at both primes $\mathfrak{q}$ above $19$ (computed, exact; Appendix A.9). By Lemma 7.1(2) with $\ell=19$, either $19\mid z$ and $7\mid20$, or $19\nmid z$ and $7$ divides $\gcd(s,v)$; by Table 4, both are impossible unless $19\mid xy$.
\end{proof}

\begin{namedrem}{Remark 9.8}[{The three remaining classes}]
The class $(2^5\sqrt5^2;114)$ is the twist of $(2^5\sqrt5;37)$ by $\chi_{\sqrt5}$, and $(2^6\sqrt5^2;411)$ has the same eight minimal polynomials as $(2^5\sqrt5;37)$ and twists to $(2^5\sqrt5^2;114)$; a newform of level $2^5\sqrt5$ is an unramified twist of the Steinberg representation at $\sqrt5$. The class $(2^6\sqrt5^2;360)$ is the twist of $(2^5\sqrt5^2;85)$ by $\chi_2$. The root-number test of Proposition 9.3 does not exclude $(2^5\sqrt5^2;114)$: its twist by $\psi_\varphi$ is $(2^5\sqrt5^2;52)$, with $W_2=-1$, against $W_2=+1$ for $(2^5\sqrt5^2;114)$. The side conditions restrict the local data of a solution only at the primes above $3$, $11$ and $19$. Even with $29\nmid y$ added to the first alternative of Proposition 9.7, the restricted data at $3$, $11$ and $29$ still admit all three classes in the test of Lemma 6.4, and under the second alternative the restricted data at $3$ and $19$ still admit $(2^6\sqrt5^2;360)$ (computed, one implementation). So the tests of Section 6 do not exclude the classes that remain in Proposition 9.7.
\end{namedrem}

\subsection{Local types at \texorpdfstring{$\sqrt5$}{sqrt(5)}}

Let $I_v\subset G_{K_v}$ be the inertia group, $\varpi=\sqrt5$, and let $\kappa:I_v\to\mu_4$ be the character $\kappa(g)=g(\varpi^{1/4})/\varpi^{1/4}$. It has order $4$, and $\kappa^2=\chi_5|_{I_v}$: every quadratic character of $I_v$ factors through the procyclic tame inertia group, so $I_v$ has only one, and $\chi_5|_{I_v}$ is non-trivial because $\mathbb{Q}_5(\zeta_5)/K_v$ is ramified. For a solution we write $N=v_5(x^4+y^5)=p\,v_5(z)$.

\begin{named}{Proposition 9.9}[{Inertia at $\sqrt5$}]
Let $p$ be an odd prime, $(x,y,z)$ a primitive solution of (1.1), $t=-y^5/x^4$, and suppose that $\sigma(t)=0$. Let $\lambda'\nmid5$ be a finite place of $K$.
\begin{enumerate}
\item If $5\nmid z$, then $\rho_{h_0(t),\lambda'}|_{I_v}\cong\kappa\oplus\kappa^{-1}$. Equivalently, the local component of $h_0(t)$ at $v$ is a principal series $\pi(\mu,\mu^{-1})$ with $\mu|_{\mathcal{O}_{K_v}^\times}$ of order $4$, and $\varepsilon(\tfrac12,\pi(\mu,\mu^{-1}))=\mu(-1)=-1$.
\item If $5\mid z$, then $I_v$ acts unipotently and non-trivially on $\rho_{h_0(t),\lambda'}$: the local component of $h_0(t)$ at $v$ is an unramified twist of the Steinberg representation, and $n_v(h_0(t))=1$.
\end{enumerate}
\end{named}

The same holds for $J_{x,y}$ in case (1); in case (2), $\rho_{J_{x,y},\lambda'}|_{I_v}$ is $\kappa^2$ times a non-trivial unipotent representation.

\begin{proof}
Let $s\in\bar{\mathbb{Q}}_5$ with $s^2=x^4+y^5$, $L=\mathbb{Q}_5(s)$, and $w_\pm=-x^2\pm s$. Then $w_+w_-=-y^5$, and with $\beta=s/x^2$ the element $\zeta$ of Lemma 4.3 is $(1+\beta)/(1-\beta)=w_-/w_+$. By Lemma 4.3, $\sigma(t)=0$ means that $w_-/w_+$ is a fifth power in $L$; then so is $w_+^2=-y^5\,w_+/w_-$, and so is $w_+$. Choose $a\in L$ with $a^5=w_+$ and put $b=-y/a$, so that $b^5=w_-$. For $X=u-y/u$ one has $X^5+5yX^3+5y^2X=u^5-y^5u^{-5}$; hence the roots of $f(X)=X^5+5yX^3+5y^2X+2x^2$ are $X_k=\zeta_5^ka+\zeta_5^{-k}b$, $k\in\mathbb{Z}/5$, and
\begin{equation*}
X_j-X_l=(\zeta_5^j-\zeta_5^l)\,(a-b\,\zeta_5^{-j-l}).
\end{equation*}
Let $\lambda_0=1-\zeta_5$, and let $v$ also denote the valuation of $\bar{\mathbb{Q}}_5$ with $v(5)=1$, so that $v(\lambda_0)=\tfrac14$. For $g\in I_{\mathbb{Q}_5}$ write $g(\zeta_5)=\zeta_5^{n(g)}$; then $g(\lambda_0)=\lambda_0u$ with $u\equiv n(g)\pmod{\lambda_0}$. The group $I_v$ consists of the $g\in I_{\mathbb{Q}_5}$ with $n(g)=\pm1$, and $n|_{I_v}=\chi_5|_{I_v}=\kappa^2$.

(1) Since $5\nmid z$, $s$ is a unit, $L/\mathbb{Q}_5$ is unramified, $a,b\in\mathcal{O}_L$, and $a^5-b^5=2s$ is a unit. As $(a-b)^5\equiv a^5-b^5\pmod 5$, $a-b$ is a unit, and $v(X_j-X_l)=\tfrac14$ for all $j\ne l$. Put
\begin{equation*}
X_k'=\frac{X_k-X_0}{\lambda_0}=-(1+\zeta_5+\dots+\zeta_5^{k-1})(a-b\,\zeta_5^{-k})\equiv-k(a-b)\pmod{\lambda_0}.
\end{equation*}
Over $L(\zeta_5,\sqrt{\lambda_0})$ the substitution $X=X_0+\lambda_0X'$, $Y=\lambda_0^{5/2}Y'$ turns $C_{x,y}$ into $Y'^2=\prod_k(X'-X_k')$, a model with good reduction whose special fibre is $\bar C:\ y^2=\xi^5-c^4\xi$, $c\equiv a-b$. Let $g\in I_{\mathbb{Q}_5}$. It fixes $X_0\in L$, and $g(\sqrt{\lambda_0})=r\sqrt{\lambda_0}$ with $r^2=u$; so $g$ acts on $V_\ell(J_{x,y})$ through the automorphism $\alpha_g(\xi,y)=(\bar n\xi,\bar r^5y)$ of $\bar C$ \cite[\S2]{ST68}, where $\bar n$ and $\bar r$ are the residues of $n(g)$ and $r$, and $\bar r^2=\bar n$. If $n(g)$ generates $(\mathbb{Z}/5)^\times$, then $\bar r$ has order $8$, $\alpha_g$ has order $8$, and $\alpha_g^4(\xi,y)=(\xi,-y)$ is the hyperelliptic involution, which acts as $-1$ on $H^1(\bar C)$. So the eigenvalues of $g$ on $V_\ell(J_{x,y})$ are primitive eighth roots of unity, and, the characteristic polynomial being rational, they are the four primitive eighth roots of unity. The image of $I_v$ is generated by $\alpha_g^2$, whose eigenvalues are $i,i,-i,-i$. Each $\lambda'$-adic realisation is stable under $I_v$ and has determinant trivial on $I_v$, so $\rho_{J_{x,y},\lambda'}|_{I_v}\cong\kappa\oplus\kappa^{-1}$. Twisting by $\chi_5\theta_2$, whose restriction to $I_v$ is $\kappa^2$ ($\theta_2$ is unramified at $v$), gives $\kappa^{-1}\oplus\kappa$. The same holds for every quadratic twist of $J_{x,y}$, in particular for its twists by the eight characters $\{1,\chi_5,\chi_{-1},\chi_5\chi_{-1}\}\cdot\{1,\theta_2\}$, because the restriction to $I_v$ of a quadratic character is $1$ or $\kappa^2$; so case (1) uses only that $h_0(t)$ is a quadratic twist of $J_{x,y}$ (Step 3 of the proof of Lemma 2.6), not which twist. Finally $\varepsilon(\tfrac12,\mu)\,\varepsilon(\tfrac12,\mu^{-1})=\mu(-1)$ \cite{Tat79}, and $-1$ has order $2$ in $\mathbb{F}_5^\times$, so $\mu(-1)=-1$.

(2) Now $x$ and $y$ are units, $N\ge3$ and $v(s)=N/2$. The element $a/b\in L$ is a fifth root of $w_+/w_-=1-2s/(x^2+s)$, and $v(2s/(x^2+s))=N/2>\tfrac54$; as $L$ contains no non-trivial fifth root of unity, $a/b$ is the fifth root given by the binomial series, and $v(a/b-1)=N/2-1>\tfrac14$. Hence $v(X_j-X_l)=\tfrac12$ if $j+l\not\equiv0$, and $v(X_j-X_l)=N/2-\tfrac34$ if $j+l\equiv0$ and $j\ne l$: the roots form a cluster of depth $\tfrac12$ with the two twins $\{X_1,X_4\}$, $\{X_2,X_3\}$, and $v_5(\operatorname{disc}f)=5+2N$. With $X=X_0+\lambda_0^2X''$ and $Y=\lambda_0^5Y''$ one has $(X_k-X_0)/\lambda_0^2\equiv k^2\bar b$, and the reduction is $Y''^2=X''(X''-\bar b)^2(X''+\bar b)^2$, a rational curve with two nodes. So $J_{x,y}$ has potentially totally toric reduction, and the dual graph of its stable model consists of two loops at one vertex \cite{DDMM23}. An element $g\in I_v$ fixes $L$, which lies in $K_v\mathbb{Q}_5^{\mathrm{nr}}$; so it fixes $X_0$ and $\bar b$, and it acts on the main component by $(X'',Y'')\mapsto(X'',\bar n Y'')$ with $n=n(g)=\pm1$. For $n=-1$ this exchanges the two branches at each node (on the normalisation $\tilde y^2=X''$, $\tilde y=Y''/(X''^2-\bar b^2)$, it is $\tilde y\mapsto-\tilde y$), so $g$ reverses both loops and acts by $-1$ on the character group of the torus; for $n=1$ it acts trivially. Hence $I_v$ acts on the character group through $n|_{I_v}=\kappa^2$, and $\rho_{J_{x,y},\lambda'}|_{I_v}$ is $\kappa^2$ times a non-trivial unipotent representation \cite[IX]{SGA7}. By Lemma 2.6, $h_0(t)=J_{x,y}\otimes\chi_5\theta_2$, and twisting by $\chi_5\theta_2$ removes $\kappa^2$.
\end{proof}

\begin{namedrem}{Remark 9.10}
(1) \emph{The monodromy in the class $5\mid z$.} The twins have relative depth $N/2-\tfrac54$, so each loop has length $2N-5$ for the normalised valuation of $K_v$ \cite{DDMM23}. This is the index $n$ of the Namikawa--Ueno type $[\mathrm{III}_n]$ that PARI/GP's genus2red returns for $J_{x,y}$ over $\mathbb{Q}$ at $5$ (Appendix A.9). As $2N-5\equiv-5\pmod p$, the monodromy is not divisible by $p$, and the reduction of $h_0(t)$ modulo a prime above $p\ne5$ has conductor exponent exactly $1$ at $v$. This is not used below. (2) \emph{The normalisation.} Case (1) holds for $J_{x,y}$ and all its quadratic twists; it uses only that $h_0(t)$ is a quadratic twist of $J_{x,y}$ (Step 3 of the proof of Lemma 2.6), not which twist. In case (2) the twist matters: $J_{x,y}$ and $h_0(t)\otimes\chi_5$ have conductor exponent $2$ at $v$, while $h_0(t)=J_{x,y}\otimes\chi_5\theta_2$ (Lemma 2.6), the normalisation of the trace tables, has conductor exponent $1$. (3) \emph{The three classes.} The classes $(2^5\sqrt5^2;114)$ and $(2^6\sqrt5^2;411)$ are quadratic twists of $(2^5\sqrt5;37)$ by characters ramified at $\sqrt5$, so their local components at $v$ are twists of the Steinberg representation by a ramified quadratic character. The class $(2^6\sqrt5^2;360)$ behaves at $v$ as a depth-zero supercuspidal representation with inertia characters of order $6$ (Appendix A.9). Only their root numbers are used below.
\end{namedrem}

\begin{named}{Corollary 9.11}
Under the hypotheses of Proposition 9.7, the newform $f$ does not lie in any of the classes $(2^5\sqrt5^2;114)$, $(2^6\sqrt5^2;411)$, $(2^6\sqrt5^2;360)$. Hence $x^4+y^5=z^7$ has no primitive solution with $3\nmid z$ and with either $3\nmid y$ and $11\nmid x$, or $19\nmid xy$; that is, Theorems 3 and 4 hold for $p=7$.
\end{named}

\begin{proof}
By Proposition 9.7, $\sigma(t)=0$ and $f$ has conductor exponent $2$ at $v$. If $5\mid z$, Proposition 9.9(2) gives $n_v(\bar\rho_{h_0(t),(7)})\le n_v(h_0(t))=1$, a contradiction; this case uses Lemma 2.6. Let $5\nmid z$; this case uses only that $h_0(t)$ is a quadratic twist of $J_{x,y}$, not which twist (Remark 9.10(2)). By Proposition 9.9(1), $\bar\rho=\bar\rho_{h_0(t),(7)}$ satisfies $\bar\rho|_{I_v}\cong\bar\kappa\oplus\bar\kappa^{-1}$, as the image of $I_v$ has order $4$, prime to $7$. The local component $\pi_v$ of $f$ has conductor exponent $2$ and trivial central character, so it is a twist of the Steinberg representation by a ramified quadratic character, a principal series $\pi(\mu_1,\mu_2)$ with $a(\mu_1)=a(\mu_2)=1$ and $\mu_1\mu_2=1$, or a depth-zero supercuspidal representation. The characters of $I_v$ that occur in the corresponding Weil--Deligne representations have order dividing $24$, and reduction modulo $\mathfrak{P}$ is injective on roots of unity of order prime to $7$. By local--global compatibility at $v$ (\cite[Th\'eor\`eme~(A)]{Car86} if $\pi_v$ is special or supercuspidal; \cite[Theorem~2~and~the~remarks~after~it]{Tay89} if $\pi_v$ is a principal series), $\bar\rho_{f,\mathfrak{P}}|_{I_v}\cong\bar\kappa\oplus\bar\kappa^{-1}$ forces $\pi_v\cong\pi(\mu\alpha,\mu^{-1}\alpha^{-1})$ with $\mu|_{\mathcal{O}_{K_v}^\times}$ of order $4$ and $\alpha$ unramified, whose root number is $\mu(-1)=-1$. Since $B$ is unramified at $v$, the Atkin--Lehner eigenvalue $W_{\sqrt5}$ of $f$ is $\varepsilon(\tfrac12,\pi_v)$, as in the proof of Corollary 9.4. But the three classes have $W_{\sqrt5}=+1$ (Appendix A.9).
\end{proof}

As a control, the classes $(2^5\sqrt5^2;9)$ and $(2^6\sqrt5^2;282)$ of the trivial solutions $(0,\mp1,\mp1)$, which lie in the class $5\mid x$ with $\sigma=0$ and so have the type of Proposition 9.9(1), have $W_{\sqrt5}=-1$ in both implementations.

\begin{named}{Corollary 9.12}
Let $p\ge7$ be prime. Then $x^4+y^5=z^p$ has no primitive solution with $5\mid z$ and $3\nmid z$.
\end{named}

\begin{proof}
For $p=11$ this is Theorem 2. Let $p\ne11$ and suppose such a solution exists. Since $5\mid z$, the solution is in the class (C), so $\sigma(t)=0$ by Lemma 4.3. By Proposition 5.3, $\bar\rho_{h_0(t),\mathfrak{p}}$ is irreducible, and by Proposition 9.9(2) and Lemma 2.6 its conductor exponent at $v$ is at most $1$, so the newform $f$ of Proposition 6.2 has level $2^a(\sqrt5)^b$ with $b\le1$. Among the classes of Proposition 6.5 only $(2^4\sqrt5;11)$ has $b\le1$; it occurs only for $p=7$ and is excluded by Lemma 9.2.
\end{proof}

Theorem 5 follows: its first statement is Corollary 9.11, and its second is Corollary 9.12.

\section{Remarks}

\begin{namedrem}{Remark 10.1}[{Large images}]
Lemma 5.2 has a counterpart for dihedral images: if $\bar\rho$ is irreducible but not of large image, it is induced from one of the $15$ quadratic extensions $K(\sqrt d)$, $d\in\langle-1,\varphi,2,\sqrt5\rangle\smallsetminus\{1\}$, or its projective image is $A_4$, $S_4$ or $A_5$, which is impossible for $p\ge7$. Testing the $47$ resulting types at auxiliary primes as in Proposition 5.3 shows that under $3\nmid yz$, $11\nmid x$ and $29\nmid y$ the image is large for every prime $p\ge7$ other than $11$ and $29$; five auxiliary primes, $3,11,13,29,41$, suffice. It is not used in this paper: the proofs of Sections 7 and 9 need only irreducibility and the vanishing of eigenvalues of the CM classes. Without side conditions, the types realised by the trivial solutions (the Eisenstein type $\varepsilon$ of Lemma 5.2 and the seven dihedral types attached to the fields $K(i)$, $K(\sqrt2)$, $K(\sqrt{-2})$, $\mathbb{Q}(\zeta_{20})^+$, $\mathbb{Q}(\zeta_5)$, $K(\sqrt{5+\sqrt5})$, $K(\sqrt{-(5+\sqrt5)})$) cannot be excluded at any auxiliary prime, because some fibre of the family has trace $0$ or the Eisenstein trace there.
\end{namedrem}

\begin{namedrem}{Remark 10.2}[{Values of $t$ with good reduction outside $2$ and $\sqrt5$}]
If $z$ is a $\{2,5\}$-unit, the level of $h_0(t)$ is not lowered. Such parameters correspond to $S$-integral points, $S=\{2,5\}$, on the $720$ twists $Ax^5+Cy^4=1$ ($A$, $C$ products of $\pm1$, powers of $2$ and of $5$). These points were determined by a Thue--Mahler computation: they give the eleven values $t\in\{\tfrac12,2,\tfrac45,\tfrac54,\tfrac15,-1,5,\tfrac{80}{81},-\tfrac14,\tfrac1{81},-4\}$, none of which is a solution. This determination has certificates (bounds from linear forms in logarithms and lattice reductions) that were checked by a second program, and its final enumeration was repeated by an independent program with the same result; some steps (the $2$-adic logarithms, the initial bounds and the case analysis) have one implementation. It is not used in our proofs, since the elimination of Section 6 runs over all $t$; it is consistent with Remark 6.6.
\end{namedrem}

\begin{namedrem}{Remark 10.3}[{What remains}]
Within the method of this paper, what remains are the side conditions of Theorems 3 and 4. They cannot be removed by local arguments: the trivial solutions realise the obstructing types at every auxiliary prime. Removing them for $p\ne11$ needs a global argument for each exponent, as in Section 8, or a method that is uniform in $p$.
\end{namedrem}

\section*{Data and code availability}

The deposit at Zenodo, https://doi.org/10.5281/zenodo.25208848, contains, with SHA-256 checksums of all files: the programs written for this paper and their outputs, as listed in its README; the two implementations of the elimination of Section 6 (Appendix A.5), with the records of their runs, and the exact Hecke data of the classes used in Sections 6, 7 and 9; the two implementations of Lemma 3.3 with the certificates of the $140$ twists and a separate checker; the trace tables (i), (iii) and (iv) of Appendix A.2 with the programs that produced them, and the table (ii) that the programs of Section 8 read; one implementation of the irreducibility test of Appendix A.4; the computations of Section 8 that are listed in its README; the computations behind Lemma 2.6 and Proposition 9.9; and the Lean files of Table 7 with the outputs of the compiler.

\section*{Acknowledgments and use of generative AI}

During the preparation of this work, the author used Claude (Anthropic) to develop and check proofs, write code, search the literature, and draft the text. The author reviewed and edited the content as needed, verified all proofs, and takes full responsibility for the content of this publication.

\section*{Funding}

No funding was received for this work.

\appendix
\section{Computations and their verification}

The computations were done with PARI/GP 2.18.1 and 2.19.1 \cite{PARI}, SageMath 10.9 \cite{Sage}, which includes PARI/GP 2.17.4, and Python 3.11 with NumPy, SciPy, SymPy, python-flint, Numba and mpmath, on one or two processor cores. Except where noted, every result used in a proof was obtained by at least two implementations that share no code. The deposit described under ``Data and code availability'' contains the programs, outputs and data listed there, with SHA-256 checksums.

\subsection{Class groups, units and ranks: no conditional step}

\begin{table}[!htb]
\centering
\emph{Table 6. Class groups, units and ranks.}\\*[3pt]
\small
\begin{tabular}{@{}L{0.30\textwidth}L{0.32\textwidth}L{0.28\textwidth}@{}}
\toprule
computation & where used & status \\
\midrule
class number and units of $K$; $\mathrm{Cl}_\mathfrak{m}$, $\mathfrak{m}=2^3\sqrt5\infty_1\infty_2$ & Section 5 & classical; $\mathrm{Cl}_\mathfrak{m}$ computed from $(\mathcal{O}_K/\mathfrak{m})^\times$ and $\langle-1,\varphi\rangle$ (one implementation without PARI) \\
Brandt modules of the icosian ring & Sections 6, 7 & exact linear algebra; class number one of $\mathbb{I}$ is classical; no class group of another field \\
class groups in the $(1+i)$-descent of Lemma 3.3 & Lemma 3.3 & five fields, all of class number one, certified unconditionally (PARI's bnfcertify) \\
rank of $E(K)$, $E=$ 2.2.5.1-1331.1-f1 & Proposition 8.1 & $2$-descent with certified class groups; independently, root number and $L'(E/K,1)\ne0$ with \cite{Zha01,Nek07} \\
rank of $E(\mathbb{Q}(\zeta_5))$ & Proposition 8.3 & $2$-descents for $E$ and $E^{(d)}$ with certified class groups; independently, analytic rank one of $E$ and $E^{(d)}$ with \cite{Zha01,Nek07} \\
rank of $E_L(L)$ & Proposition 8.4 & $2$-descent over $L$; class groups of $L$ and of the field of $E_L[2]$ certified unconditionally; no analytic rank \\
ranks in the second computation of Lemma 3.3 & confirmation only & $2$-descent and \cite[Cor.~5.8]{DD11}; the descent program may use class groups computed under GRH, but the proof does not depend on it \\
\bottomrule
\end{tabular}
\end{table}

No statement of this paper uses the generalized Riemann hypothesis. The values $L'(E/K,1)=1.5742695010919\ldots$ and $L'(E^{(d)}/K,1)=4.4588669761564\ldots$ serve as cross-checks of the ranks; they were computed with PARI/GP 2.19.1 at $57$ decimal digits, and the check of the functional equation gives an error below $2^{-200}$ for both, far below the size of the values.

\subsection{Trace tables (Section 6.3)}

The sets $A(\mathfrak{q})$ for the $72$ primes of norm at most $400$ prime to $10$ were computed in four ways: (i) finite hypergeometric sums \cite[Thm.~8.15]{GPV}, \cite{BCM15}; (ii) the rigid local system of the family, through a descent of the datum over $\mathbb{Q}(\zeta_{20})$, for primes up to $991$; (iii) point counts on $C_t$ in PARI/GP (without labels of the two primes above a split $\ell$); (iv) point counts and Cartier--Manin matrices in Python, which also determine the labels. The labelled tables agree in all $12{,}156$ generic rows and all degenerate sets; the unlabelled table of (iii) agrees in all $34{,}434$ rows. Lemma 2.8(3) was verified on (iv); in (i) it holds by construction.

\subsection{The level of \texorpdfstring{$t=-1$}{t = -1}}

The eigensystem of $h_0(-1)$ occurs with multiplicity one at level $2^7(\sqrt5)^3$ (an exact eigenvector over $\mathbb{Z}[\varphi]$, checked at $72$ primes on all $51{,}200$ classes) and at none of the $28$ levels.

\subsection{Irreducibility (Proposition 5.3)}

Three implementations: two in PARI/GP, with the defining polynomials $w^2-5$ and $w^2-w-1$ for $K$ (the coordinates of characters of $\mathrm{Cl}_\mathfrak{m}$ differ between them, so characters are named by fields), and one in Python, which builds $\mathrm{Cl}_\mathfrak{m}$ by brute force without PARI. They agree type by type, at $\ell\le200$ and at $\ell\le400$.

\subsection{The elimination (Propositions 6.5, 7.4 and Lemma 7.2)}

Implementation A computes the Brandt modules, the exact characteristic polynomials of $T_\mathfrak{q}$ at eight primes (multimodular with certified bounds), the eigenvalues at $72$ primes, and the tests of Section 6.3 on whole Atkin--Lehner blocks modulo $p$, for split and inert $p$. Implementation B was written without reading the code of A. It builds its own icosian ring, splittings at $2$ and $\sqrt5$, Hecke and Atkin--Lehner operators, isolates every class of A in its own module, and runs the per-prime and joint tests class by class; for $608$ classes it produced exact $\mathbb{Q}$-bases checked in integer arithmetic. The two agree on the class numbers at all $28$ levels, on the exact characteristic polynomials at the eight primes for all $1{,}828$ classes, on the Atkin--Lehner block of every class, and on the per-prime lists of all $1{,}428$ classes at which A used $72$ primes and which are separated from old forms; B's joint-test survivors are a subset of A's for every class. For the $36$ classes involved in Propositions 6.5 and 7.4 and Section 9, A exported exact eigenvalues ($a_\mathfrak{q}(f)$ as polynomials in a generator, at $72$ primes) and generating vectors; B verified in its own module that $T_\mathfrak{q}b=P_\mathfrak{q}(T_{\mathfrak{q}_0})b$ at all $72$ primes for all $36$. Lemma 7.2 and the separation statements of Proposition 7.4 were then checked with exact arithmetic by a third, short program on these data. The joint test for inert $p$ (Lemma 6.4, used at $p=7$) has one implementation (A), run with two independent sources of the pairs $(a_\mathfrak{q},a_{\mathfrak{q}'})$.

\subsection{Local data at auxiliary primes (Table 4)}

Computed by point counting over $\mathbb{F}_\ell$ and $\mathbb{F}_{\ell^2}$ in a short Python program written for this paper; they agree with the tables of A.2. The data at $3$, $11$, $19$, $31$ and the generic data at $59$ were recounted in Lean (Appendix B), and the row $\ell=19$ also with PARI's hyperellcharpoly.

\subsection{Lemma 3.3}

The reduction to $140$ twists and the local certificates have two implementations (PARI/GP, and an exact Python program with a separate checker). A Lean 4 proof checks in the kernel the reduction to the $140$ twists, the local exclusion of $132$ of them (the $131$ certified by both programs and one more), the changes of variables of step 2 for the other $8$, and step 4, with the determination of $X_1(\mathbb{Q})$ and $X_2(\mathbb{Q})$ as named hypotheses (Appendix B). The rational points of $X_1$ and $X_2$ were determined twice, with different descents, Chabauty primes and sieves.

\subsection{The exponent \texorpdfstring{$11$}{11}}

Proposition 8.1: two implementations (PARI/GP; Sage), with different sieve and Chabauty primes; the sieve at $29$ and $41$ is also checked in Lean. Proposition 8.3: three implementations; the sieve of the first at $41$ is also checked in Lean. Proposition 8.4: the Chabauty computation has one implementation, and a partial second argument through a different correspondence covers only part of the discs; the rank of $E_L(L)$ comes from one $2$-descent program, run with certified class groups.

\subsection{The exponent \texorpdfstring{$7$}{7}}

The twist relations of Section 9 and Remark 9.8 were found by comparing the exact minimal polynomials of the Hecke eigenvalues at the eight primes, twisted by each of the $15$ non-trivial quadratic characters $\chi_d$, $d\in\langle-1,\varphi,2,\sqrt5\rangle$, with those of all $1{,}828$ classes; each twist used in a proof has a unique match at the relevant level. The resultants of Proposition 9.6(2) are exact. The root numbers of Proposition 9.3 were computed in three ways on all $32$ cells of class $X_3$. The inertia images of Lemma 9.1(1) were computed on all $64$ cells of the classes $X_1$ and $X_3$. The vanishing of the eigenvalues of $(2^5\sqrt5^2;114)$ and $(2^6\sqrt5^2;411)$ at both primes above $19$ (Proposition 9.7) is read from the exact eigenvalues of A.5, and the row $\ell=19$ of Table 4 was recomputed with PARI's hyperellcharpoly. The tests with restricted local data in Remark 9.8 have one implementation.

The Atkin--Lehner eigenvalues $W_{\sqrt5}=+1$ of $(2^5\sqrt5^2;114)$, $(2^6\sqrt5^2;411)$, $(2^6\sqrt5^2;360)$ and $W_{\sqrt5}=-1$ of $(2^5\sqrt5^2;9)$, $(2^6\sqrt5^2;282)$ were computed in both implementations. The class $(2^6\sqrt5^2;411)$ shares its eight minimal polynomials with the oldforms of $(2^5\sqrt5;37)$; in the Atkin--Lehner block $(W_2,W_{\sqrt5})=(+1,+1)$ the common kernel of the eight factors has dimension $4$, namely the class and one of the four old copies, which lie one in each block. The class $(2^6\sqrt5^2;360)$ has the pattern of a depth-zero supercuspidal representation at $\sqrt5$ with inertia characters of order $6$: its eight quadratic twists by characters ramified at $\sqrt5$ have exponent $2$ at $\sqrt5$ and $W_{\sqrt5}=-1$, and its seven twists by characters unramified at $\sqrt5$ have $W_{\sqrt5}=+1$. The reduction data in the proof of Proposition 9.9 were checked with PARI/GP 2.19.1 (genus2red and $5$-adic arithmetic in $\mathbb{Q}_5(\zeta_5)$) on $184$ parameters in the four $5$-adic classes, with no failure: conductor exponent $4$ at $5$ of $J_{x,y}$ over $\mathbb{Q}$ when $\sigma(t)=0$ and $5$ when $\sigma(t)=1$; Namikawa--Ueno type $[\mathrm{VII}]$ when $5\nmid x^4+y^5$ and $\sigma(t)=0$, $[\mathrm{VIII}\text{-}1]$ when $\sigma(t)=1$, and $[\mathrm{III}_{2N-5}]$ when $5\mid x^4+y^5$; $v_5(\operatorname{disc}f)=5+2N$; and, on the $55$ parameters with $L=\mathbb{Q}_5$ and $\sigma(t)=0$, the explicit roots, their pairwise valuations and the residues $-k(a-b)$. The script and its output are in the deposit.

For Lemma 2.6 (script dihedral\_check.gp in the deposit): the maps $D_t\to C_t$ and $D_t\to E'_t$ and the relation between $E'_t$ and $E_t$ were checked symbolically; the identity $a(D_t)=a(E'_t)+2a(C_t)$ and $\#D_t(\mathbb{F}_\ell)\equiv2\pmod5$ hold on all $304$ fibres over $\mathbb{F}_\ell$, $\ell\equiv1\pmod5$, $\ell\le101$; the congruence $a(C_t)\equiv2\,\chi_5\theta_2(\mathfrak{q})\,a(E_t)\pmod5$ of Lemma 2.6 holds on all $1{,}980$ fibres at the $20$ split primes $\ell<200$ and on all $508$ fibres over $\mathbb{F}_{\ell^2}$ for $\ell=3,7,13,17$. Of the eight twists $J_t\otimes\chi$, $\chi\in\{1,\chi_5,\chi_{-1},\chi_5\chi_{-1}\}\cdot\{1,\theta_2\}$, only $\chi=\chi_5\theta_2$ satisfies the congruence at the three points $(\ell,t)=(11,2),(19,2),(29,2)$; the proof of Lemma 2.6 needs only the single point $(19,2)$.

\section{Formal verification}

\textbf{What the kernel checked.} The finite steps listed in Table 7 are proved in Lean 4 (Lean 4.36.0, Mathlib commit \texttt{fc4f59e5}); names are given without their namespace. No file uses \texttt{sorry} or \texttt{native\_decide}: every decision is made by the kernel. For each theorem in Table 7, \texttt{\#print axioms} reports no axioms other than \texttt{propext}, \texttt{Classical.choice} and \texttt{Quot.sound}.

\begin{center}
\emph{Table 7. Statements checked in the kernel of Lean 4.}\\*[3pt]
\small
\begin{tabular}{@{}L{0.37\textwidth}L{0.34\textwidth}L{0.19\textwidth}@{}}
\toprule
statement & Lean names & named hypotheses \\
\midrule
Lemma 3.3: a solution-shaped $t$ on the parametrised locus gives a point of the required shape on one of the $140$ twists & \texttt{reduction} & none \\
Lemma 3.3(1): $132$ of the twists have no such point; soundness of the certificate checker & \texttt{local\_exclusion\_132}, \texttt{checkTwist\_sound} & none \\
Lemma 3.3(2), (4): the other $8$ twists have no such point with $t\ne0,1$ & \texttt{survivors\_closed} & \texttt{X1Points}, \texttt{X2Points} \\
Lemma 3.3: no $t=-y^5/x^4$ with $1-t=z^p/x^4$ on the locus & \texttt{lemma33\_solution\_form}, \texttt{lemma33\_no\_solution\_shaped} & \texttt{X1Points}, \texttt{X2Points} \\
Proposition 5.3, with the primes $(3)$, $\mathfrak{p}_4$, $\mathfrak{p}_8$, $(13)$ & \texttt{prop53}, \texttt{no\_reducible\_type} & \texttt{Lemma52J} \\
Lemma 7.2 on the exported eigenvalues & \texttt{lemma72}, \texttt{inert\_counts}, \texttt{consequences} & none \\
Table 4, and which fibres pass the test of Lemma 7.1 at $3$, $11$, $19$, $59$ for every $p\ge7$ & \texttt{table4\_row3}, \texttt{table4\_row11}, \texttt{table4\_row19}, \texttt{table4\_row59}, \texttt{table4\_consequence} & none \\
Proposition 8.4(1): at $31$ only the fibres with $31\mid x$ pass, for every $p\ge7$ & \texttt{prop84\_step1} & none \\
Proposition 8.1(3): the sieve at $29$ and $41$ & \texttt{sieve\_29\_41} & none \\
Proposition 8.3, computation 1: the sieve at $41$ & \texttt{qzeta5\_sieve41} & none \\
\bottomrule
\end{tabular}
\end{center}

\textbf{What is assumed.} \texttt{X1Points} and \texttt{X2Points} state that $X_1(\mathbb{Q})$ and $X_2(\mathbb{Q})$ consist of the eight known points each; this is the result of Lemma 3.3(2), (3), obtained by two computations. \texttt{Lemma52J} states Lemma 5.2, together with Lemmas 2.7, 2.8 and 5.1, for the representations of $J_{x,y}$. The theorems for Lemma 7.2 concern the exported exact eigenvalues; that these are the Hecke eigenvalues of the newforms is the computation of Appendix A.5. The theorems for Table 4 and Proposition 8.4(1) recount the Frobenius data of all fibres at $3$, $11$, $19$, $31$ and of the generic fibres at $59$ by point counting, and decide which fibres pass the test; that the local data of a solution are those of Lemma 2.7, and Lemma 7.1 itself, are not formalised. The two sieve theorems concern finite tables; their application to $E(K)$ and $E(\mathbb{Q}(\zeta_5))$ uses the generators of Propositions 8.1 and 8.3, the good reduction of $E$ and of $s$ at the primes used, and the function $s$, which are recorded in the files but are not hypotheses of the Lean theorems. Not checked in Lean: the parametrisation of $X_0(10)$, the determination of $X_1(\mathbb{Q})$ and $X_2(\mathbb{Q})$, the elimination of Section 6, the $p$-adic steps of Section 8, and the theoretical arguments.

\textbf{Where the files are.} In the deposit described under ``Data and code availability'', with the outputs of the compiler.

\end{document}